\documentclass[10pt]{amsart}
\usepackage[all]{xy}
\usepackage{graphicx}%
\usepackage{multirow}%
\usepackage{amsmath,amssymb,amsfonts}%
\usepackage{amsthm}%
\usepackage{mathrsfs}%
\usepackage[title]{appendix}%
\usepackage{xcolor}%
\usepackage{textcomp}%
\usepackage{manyfoot}%
\usepackage{booktabs}%
\usepackage{algorithm}%
\usepackage{algorithmicx}%
\usepackage{algpseudocode}%
\usepackage{listings}%
\usepackage{setspace}

\def\bf{\mathbf{f}}
\def\bV{\mathbf{V}}
\def\bE{\mathbf{E}}
\def\Hom{\mathrm{Hom}}
\def\mD{\mathcal{D}}

\def\mQ{\mathcal{Q}}

\def\mK{\mathcal{K}}
\def\mE{\mathcal{E}}
\def\mF{\mathcal{F}}

\def\FL{\rm{FL}}

\newtheorem{theorem}{Theorem}[section]
\newtheorem{lemma}[theorem]{Lemma}
\newtheorem{corollary}[theorem]{Corollary}
\newtheorem{definition}[theorem]{Definition}
\newtheorem{proposition}[theorem]{Proposition}

\newtheorem{remark}[theorem]{Remark}

\begin{document}

\title[Geometric Lusztig's symmetries]
{On geometric realization of Lusztig's symmetries}
\author[Lan]{Yixin Lan}

\address{Max Planck Institute for mathematics, Bonn, 53111, German}
 \email{lanyx1997@mpim-bonn.mpg.de (Y.Lan)}

\begin{abstract}
With the categorical $\mathfrak{g}$-action on localized mixed Hodge modules on quivers, one can define the derived equivalences via Rickard complexes. On the other hand, Lusztig's symmetries can be realized by geometric BGP reflections. We establish the relation between these two constructions.
\end{abstract}

\keywords{Mixed Hodge modules, Rickard complex, BGP reflection}

\subjclass[2000]{16G20, 17B37}

\date{\today}

\bibliographystyle{abbrv}

\maketitle

\setcounter{tocdepth}{1}\tableofcontents
\begin{spacing}{1.5}
\section{Introduction}\label{sec:intro}
Given a Cartan datum $(I,(-,-))$, we can associate a Kac-Moody Lie algebra $\mathfrak{g}$ and the quantized enveloping algebra (or quantum group) $\mathbf{U}=\mathbf{U}_{v}(\mathfrak{g})$. Let $\bf$ be the algebra  generated by $\theta_{i}, i \in I$ and modulo the quantum Serre relations. The algebra $\bf$ is canonically isomorphic to the positive or negative part of $\mathbf{U}$  via $x \in \bf \mapsto x^{\pm} \in \mathbf{U}^{\pm}$.

There are automorphisms $T'_{i,1}$ and $T''_{i,-1}$ of $\mathbf{U}$, which are called Lusztig's symmetries and satisfy the braid relation. Fix $i \in I$, and let $\bf[i]$ (resp. $^{\sigma} \bf[i]$) be the subalgebra of $\bf$ generated by the elements $f(i,j,m)$ (resp. $f'(i,j,m)$ for various $j \in I$, where 
$$ f(i,j,m)=\sum\limits_{r+s=m} (-1)^{r} v_{i}^{-r(a_{i,j} -m+1 )} \theta^{(r)}_{i}\theta_{j} \theta^{(s)}_{i}  \in \bf , $$
$$ f'(i,j,m)=\sum\limits_{r+s=m} (-1)^{r} v_{i}^{-r(a_{i,j} -m+1 )} \theta^{(s)}_{i}\theta_{j} \theta^{(r)}_{i}  \in \bf , $$
and $a_{i,j}= -\langle \alpha_{i},\alpha^{\vee}_{j} \rangle$, $v_{i} =v^{\frac{ \langle \alpha_{i},\alpha^{\vee}_{i}\rangle}{2}}$. The Lusztig's symmetries on $\mathbf{U}$ satisfy the following equations
\begin{equation}\label{E1}
	T''_{i,-1} ( f'(i,j,m)^{-} )= f(i,j, a_{i,j}-m)^{-},
\end{equation}
\begin{equation}\label{E2}
	T'_{i,1} ( f(i,j,m)^{-} )= f'(i,j, a_{i,j}-m)^{-}.
\end{equation}

For an integrable module $M$ of $\mathbf{U}$, there are also symmetries $T'_{i,1}$ and $T''_{i,-1}$ of $M$ such that for any $u \in \mathbf{U}$ and $m \in M$,
\begin{equation}\label{CFTG}
	\begin{split}
		T'_{i,1}(um)= T'_{i,1}(u) T'_{i,1}(m),  \\
		T''_{i,-1}(um)= T''_{i,-1}(u) T''_{i,-1}(m). 
	\end{split}
\end{equation}

In particular, 
\begin{equation} \label{CTF}
	\begin{split}
		T'_{i,1}F^{(m)}_{j}= (\sum\limits_{r+s=ma_{i,j}} (-1)^{r} v_{i}^{-r} F^{(s)}_{i}F^{(m)}_{j} F^{(r)}_{i}) T'_{i,1};\\
		T'_{i,1}E^{(m)}_{j}= (\sum\limits_{r+s=ma_{i,j}} (-1)^{r} v_{i}^{r} E^{(r)}_{i}E^{(m)}_{j} E^{(s)}_{i}) T'_{i,1}. 
	\end{split}
\end{equation}

\subsection{Geometric BGP reflection}
In \cite{MR1088333},\cite{MR1227098} and \cite{MR1653038}, Lusztig provides a geometric realization of $\bf$ for symmetric $\mathfrak{g}$. He considers the moduli space $\mathbf{E}_{\nu}$ of quiver representations and introduces his category $\mathcal{Q}_{\nu}$  of semisimple perverse sheaves (complexes).  Perverse sheaves in $\mathcal{Q}_{\nu}$ are called Lusztig sheaves. By using Grothendieck's six operators, the induction functor  $\mathbf{Ind}^{\nu}_{\nu',\nu''}$ and the restriction functor $\mathbf{Res}^{\nu}_{\nu',\nu''}$ have been defined. Together with the induction and restriction functors, the Grothendieck group $\mathcal{K}$ of the category $\coprod \limits_{\nu}\mathcal{Q}_{\nu}$ becomes a bialgebra, which is canonically isomorphic to the integral form of the half quantum group $\bf$. 

In \cite{XZ}, following Lusztig's construction, the authors provide a geometric realization of Lusztig's symmetries $T'_{i,\pm 1}$ and $T''_{i,\pm}$ between $\bf[i]$ and $^{\sigma} \bf[i]$ via geometric BGP reflections of quivers.  The geometric BGP reflection of the constant sheaf on the moduli space $\bE_{j}$ is $j_{\ast}( \mathbb{Q}|_{ \bE_{a_{i,j}i+j,0}}),$ where $\bE_{a_{i,j}i+j,0}$ is a certain open subvariety of $\bE_{a_{i,j}i+j,0 }$ and $j$ is the inclusion. They show that the image of $j_{\ast}( \mathbb{Q}|_{ \bE_{a_{i,j}i+j,0}})$ in the Grothendieck group  is spanned by the images of Lusztig's sheaves. The formulas \ref{E1} and \ref{E2} hold  in the Grothendieck group of Lusztig's sheaves with the identification given by the canonical isomorphism.   Similar construction is also considered in \cite{diaconescu2026cohomological}.

\subsection{Categorical $\mathfrak{sl}_{2}$-actions and Rickard complexes}
Going back to  \cite{BLM}, the space of functions  $\bigoplus\limits_{0 \leqslant k  \leqslant N}\mathbb{C} [\mathbf{Gr}(k,N)]$ on Grassmannians (over finite fields) has a structure of $\mathbf{U}(\mathfrak{sl}_{2})$-modules. Using the six functor formalism, there is a natural categorification of this construction. Consider the categories $\mD^{b}_{c}(\mathbf{Gr}(k,N))$ of constructible sheaves on Grassmannians over $\mathbb{C}$, the natural incidence correspondence defines functors  $\mE : \mD^{b}_{c}(\mathbf{Gr}(k,N)) \rightarrow \mD^{b}_{c}(\mathbf{Gr}(k-1,N)) $  and $\mF : \mD^{b}_{c}(\mathbf{Gr}(k-1,N)) \rightarrow \mD^{b}_{c}(\mathbf{Gr}(k,N))$, which  satisfy the defining relations of $\mathbf{U}(\mathfrak{sl}_{2})$ by \cite{zheng1}. 

With Riemann-Hilbert correspondence, the functors $\mE$ and $\mF$ are defined among categories of $\mD$-modules, and can be lifted to filtered $\mD$-modules ($\mD_{X,h}$-modules). The authors in \cite{CDK} consider the categorical $\mathfrak{sl}_{2}$-action on the categories of $\mD_{X,h}$-modules on Grassmannians. Using the idea of \cite{CR}, the Rickard complex $\mathcal{T}$ defines derived equivalences between the bounded derived categories of filtered $\mD_{X,h}$-modules of $ \mathbf{Gr}(k,N)$ and $\mathbf{Gr}(N-k,N)$. Moreover, the kernel corresponding to the Rickard complex $\mathcal{T}$ is  explicitly determined by the weight filtration of the mixed Hodge module $j_{\ast} {\rm{IC}_{Z_{0}}}$, where $Z_{0} \subseteq  \mathbf{Gr}(k,N) \times \mathbf{Gr}(N-k,N)$ is the open subset defined by $ V \cap V' =0$ and $j:Z_{0} \rightarrow \mathbf{Gr}(k,N) \times \mathbf{Gr}(N-k,N)$ is the inclusion. 

Replacing $\mathfrak{sl}_{2}$ by a symmetric Kac-Moody Lie algebra $\mathfrak{g}$,  the authors in \cite{Zheng2} and \cite{Web19} define  categorical $\mathfrak{g}$ actions on a quotient category of the category of equivariant constructible sheaves and $\mD$-modules on an affine space related to the quiver respectively. In \cite{BR}, these constructions are lifted to $\mD_{X,h}$-modules of quantized quiver varieties.

\subsection{Main results}

It is natural to seek for commutative relations of $T_{i}$ and categorical actions, which categorifies equations (\ref{CFTG}) or (\ref{CTF}).  Such relations of functors for simply laced $\mathfrak{g}$ have appeared in \cite{CK}, which is used to prove the braid relation of $T_{i}$ and $T_{j}$. In \cite{ALLAR}, the relation above is one of the relations defining the internal braid group action of  categorified $\dot{\mathbf{U}}$. The purpose of this article is to establish such relations for arbitrary symmetric $\mathfrak{g}$ by studying the  Rickard complex and the geometric BGP reflection functors arising from mixed Hodge modules on quivers.

We consider certain quotient $\mD_{\nu,\omega}/ \mathcal{N}_{\nu,\omega}$  of the equivariant derived categories $\mD_{\nu,\omega}$ of mixed Hodge modules on quiver moduli spaces and define a categorical $\mathfrak{g}$-action on them.  On the one hand, the Rickard complex associated to the subalgebra $\mathfrak{sl}_{2} \subseteq \mathfrak{g}$ generated by $E_{i},F_{i}$ defines an equivalence $T_{i}: \mD_{\nu,\omega}/ \mathcal{N}_{\nu,\omega} \rightarrow  \mD_{\nu',\omega}/ \mathcal{N}_{\nu',\omega}$, where $\nu'=s_{i}(\nu)$ is the dimension vector obtained from $\nu$  by applying the simple reflection at $i$. On the other hand, the induction functor of $j_{\ast}( \mathbb{Q}|_{ \bE_{ma_{i,j}i+mj,0}})$ defines a functor $\mF^{(m)}_{ij}:\mD_{\nu',\omega}/ \mathcal{N}_{\nu',\omega} \rightarrow \mD_{\nu,\omega}/ \mathcal{N}_{\nu,\omega}$, where $\nu= \nu' + ma_{i,j}i +mj$. Using the explicit description of $T_{i}$, we can prove the following theorem.
\begin{theorem} (Proposition \ref{P4}, \ref{P5}, \ref{P7}) 
	Take dimension vectors $\nu'$ and $\nu''$ such that $\nu''= s_{i} (\nu'+mj)$.
	\begin{enumerate}
		\item We have an isomorphism of functors $$ \mF^{(m)}_{ij} T_{i} \cong T_{i} \mF^{(m)}_{j}:  \mD_{\nu',\omega}/ \mathcal{N}_{\nu',\omega} \rightarrow \mD_{\nu'',\omega}/ \mathcal{N}_{\nu'',\omega}.$$
		\item The weight filtration of $j_{\ast}( \mathbb{Q}|_{ \bE_{ma_{i,j}i+mj,0}})$ induces an isomorphism
		$$\mF^{(m)}_{ij} \cong  ( \mF^{(m)}_{j}\mF^{(ma_{i,j})}_{i}\langle -ma_{i,j} \rangle \rightarrow  \mF_{i}\mF^{(m)}_{j}\mF^{(ma_{i,j}-1)}_{i}\langle -ma_{i,j}+1 \rangle \rightarrow \cdots  \rightarrow \mF^{(ma_{i,j})}_{i}\mF^{(m)}_{j}).$$
		In particular, we have an isomorphism of functors categorifying the equation (\ref{CTF})
		$$ ( \mF^{(m)}_{j}\mF^{(ma_{i,j})}_{i}\langle -ma_{i,j} \rangle \rightarrow  \mF_{i}\mF^{(m)}_{j}\mF^{(ma_{i,j}-1)}_{i}\langle -ma_{i,j}+1 \rangle \rightarrow \cdots  \rightarrow \mF^{(ma_{i,j})}_{i}\mF^{(m)}_{j}) T_{i} \cong T_{i} \mF^{(m)}_{j}.  $$ 
	\end{enumerate}
\end{theorem}

\subsection{The structure of the paper}
In Section 2, we recall the definition of the categorical action. In Section 3, we introduce the categorical action of mixed Hodge modules on Grassmannians. In Section 4, we generalize  the construction to quivers and prove our main results.

\section{Categorical action}

\subsection{Notations}

In this paper, we use the notation $[n]= \frac{v^{n}-v^{-n}}{v-v^{-}}$, $[n]!= [n] [n-1] \cdots [1]$ and $\left[\begin{matrix} n \\ k \end{matrix}\right]=\frac{ [n]! }{[k]! [n-k]!}. $

For a 1-morphism $A$ in a graded 2-category $\mK$ with auto-equivalence $\langle 1 \rangle$ and a Laurent polynomial $f= \sum\limits_{a} f_{a}v^{a} \in \mathbb{N}[v^{\pm}] $, we write $\oplus_{f} A$ for the direct sum $\oplus_{a} (A \langle a \rangle)^{\oplus f_{a}}$. In particular, $\oplus_{[n]}A = \oplus^{n-1}_{k=0} A \langle n-1-2k \rangle$.

\subsection{categorical action}

A categorical $\mathfrak{sl}_{2}$ action with target $\mathcal{K}$ consists of the following data.
\begin{enumerate}
	\item A graded, additive $\mathbb{Q}$-linear, idempotent complete 2-category $\mathcal{K}$. We denote the grading shift by $\langle 1 \rangle$.
	\item For each $\lambda \in \mathbb{Z}$, there is an object $\lambda \in \mathbb{K}$. We denote $\mK(\lambda,\lambda')= \Hom_{\mK} (\lambda,\lambda')$ for the Hom category.
	\item 1-morphisms $\mE(\lambda)\in \mK(\lambda-1,\lambda+1)$ and $\mF(\lambda)\in \mK(\lambda+1,\lambda-1)$ for $\lambda \in \mathbb{Z}$.  For convenience we sometimes omit $\lambda$ if there is no ambiguity,
	\item 2-morphisms $X(\lambda): \mF(\lambda)\langle -1 \rangle  \rightarrow  \mF(\lambda)\langle 1 \rangle$ and $T(\lambda): \mF(\lambda+1)\mF(\lambda-1)\langle 1 \rangle  \rightarrow  \mF(\lambda+1)\mF(\lambda-1)\langle -1 \rangle $.
\end{enumerate}
The data satisfy the following conditions.
\begin{enumerate}
	\item For $\lambda \gg 0 $ and $\lambda \ll 0$, the object $\lambda \in \mK$ is zero.
	\item There are isomorphisms $ \mE(\lambda)_{R} \cong \mF(\lambda)\langle \lambda \rangle$ and $ \mE(\lambda)_{L} \cong \mF(\lambda)\langle -\lambda \rangle$.
	\item The $\mE$ and $\mF$ satisfy the $\mathfrak{sl}_{2}$-relation: If $\lambda \leqslant 0$, then $$\mF(\lambda +1)\mE(\lambda+1) \cong \mE(\lambda-1) \mF(\lambda -1) \oplus_{[-\lambda]} Id_{\lambda} \in \mK(\lambda,\lambda). $$
	If $\lambda \geqslant 0$, then $$\mE(\lambda -1)\mF(\lambda-1) \cong \mF(\lambda+1) \mE(\lambda +1) \oplus_{[\lambda]} Id_{\lambda} \in \mK(\lambda,\lambda). $$
	\item The $X$ and $T$ satisfy the nil affine Hecke relations:
	$$ T^{2}(\lambda)=0, $$
	$$ (I T(\lambda -1)) \circ (T(\lambda+1) I) \circ  (I T(\lambda -1))= (T(\lambda+1) I) \circ  (I T(\lambda -1)) \circ (T(\lambda+1) I) , $$
	$$ (X(\lambda +1) I) \circ T(\lambda )-T(\lambda ) \circ (I X(\lambda -1))=I=   -(I X(\lambda -1) ) \circ T(\lambda )+ T(\lambda ) \circ ( X(\lambda +1)I). $$
	\item For $\lambda \in \mK$, the Hom space $\Hom (Id_{\lambda},Id_{\lambda} \langle i \rangle )$ is zero if $i < 0$ and one dimensional if $i=0$.
\end{enumerate}

\section{Mixed Hodge modules on Grassmannian}
\subsection{Mixed Hodge modules and the square root of Tate twists}
For a field $\mathbf{k} \subseteq \mathbb{R}$ and a smooth variety $X$, Saito defines an abelian category ${\rm{MHM}}(X,\mathbf{k})$ of mixed Hodge modules on $X$. We denote its bounded derived category by $\mathcal{D}^{b}({\rm{MHM}}(X,\mathbf{k}) )$. See details in \cite{saito1990mixed}.

For a variety $X$, tensoring with the Tate module $\mathbf{k}(1)=(\mathbb{C},F,2\pi \sqrt{-1} \mathbf{k})$ defines a functor $(1): \mathcal{D}^{b}({\rm{MHM}}(X,\mathbf{k}) )  \rightarrow  \mathcal{D}^{b}({\rm{MHM}}(X,\mathbf{k}) )$, which is called the Tate twist.

In order to construct self-dual IC complex, we need to add the square root of the Tate twist. Let $\mathcal{D}^{b}({\rm{MHM}}(X,\mathbf{k}) )^{1/2}$ be the category $\mathcal{D}^{b}({\rm{MHM}}(X,\mathbf{k}) ) \bigoplus \mathcal{D}^{b}({\rm{MHM}}(X,\mathbf{k}) )$ and let $(\frac{1}{2})$ be the functor sending $\mathcal{F}=(\mathcal{F}_{1},\mathcal{F}_{2})$ to $(\mathcal{F}_{2}(1),\mathcal{F}_{1})$. Regard $\mathcal{D}^{b}({\rm{MHM}}(X,\mathbf{k}) )$ as the full subcategory of $\mathcal{D}^{b}({\rm{MHM}}(X,\mathbf{k}) )^{1/2}$ via the map $\mathcal{F} \mapsto (\mathcal{F},0)$, then it's easy to check that $(\frac{1}{2})^{2}=(1)$ on $\mathcal{D}^{b}({\rm{MHM}}(X,\mathbf{k}) )$. The construction of six functors are also naturally extended to $\mathcal{D}^{b}({\rm{MHM}}(X,\mathbf{k}) )^{1/2}$.

When $\mathbf{k}=\mathbb{Q}$, the category $\mathcal{D}^{b}({\rm{MHM}}(X,\mathbf{k}) )^{1/2}$ is a graded, additive, $\mathbb{Q}$-linear category with the auto equivalence $\langle 1 \rangle =[1] (\frac{1}{2})$, where $[1]$ is the suspension functor (cohomological shift) of the derived category. In this paper, for a smooth variety $X$, we denote the self dual IC complex by ${\rm{IC}}_{X}= \underline{\mathbb{Q}}^{H}_{X} \langle \dim (X) \rangle  \in \mathcal{D}^{b}({\rm{MHM}}(X,\mathbf{k}) )^{1/2}$. In general, for a smooth variety $U \subset \overline{U}$ in its closure, we denote $ {\rm{IC}}_{\overline{U}}$ by the middle extension of ${\rm{IC}}_{U}$.

\subsection{Categorical action involving Grassmannians}\label{S3.2}
The construction of categorical actions and Rickard complex in this section is almost the same as that in \cite[Section 8]{CDK}, after replacing filtered $\mD$-modules by mixed Hodge modules. To make the article self-contained, we sketch the construction for mixed Hodge modules  in this section.

For a fixed integer $N$, we define a 2-category $\mK$ with objects $\lambda \in \{ -N, -N+2, \cdots, N-2,N \}$ and 1-morphism categories $\mK(\lambda,\lambda')$ are given by the category  $\mathcal{D}^{b}({\rm{MHM}}( \mathbf{Gr} (k,N) \times \mathbf{Gr} (k',N),\mathbb{Q}) )^{1/2}$  of mixed Hodge modules on products of Grassmannians such that $\lambda=N-2k$ and $\lambda'=N-2k'$. We denote the dimension of $\mathbf{Gr} (k,N)$ by $d_{k}=k(N-k)$.

For $\lambda=N-2k+1$,  we consider the following correspondence
\[
\xymatrix{
	& C_{\lambda}  \ar[dl]_{p_{1}} \ar[dr]^{p_{2}}
	&  \\	
	\mathbf{Gr} (k,N)
	& 
	& \mathbf{Gr} (k-1,N),
}
\]
where  $C_{\lambda} \subseteq \mathbf{Gr} (k,N) \times \mathbf{Gr} (k-1,N) $ consisting of $(V,V')$ such that $V' \subseteq V$, and $p_{1}$ and $p_{2}$ are natural maps forgetting $V'$ and $V$ respectively. The 1-morphisms of categorical action are defined by  
$$\mE(\lambda)= {\rm{IC}}_{C_{\lambda}} \langle -d_{k} \rangle,$$
$$ \mF(\lambda)= {\rm{IC}}_{C_{\lambda}} \langle -d_{k-1} \rangle.$$

For any object $L$ in $\mK(\lambda,\lambda')$, we associate a functor $\Phi_{L}: \mathcal{D}(\lambda) \rightarrow \mathcal{D}(\lambda') $ by
$$\Phi_{L}= (p_{2})_{\ast}(p^{\ast}_{1}(-) \otimes L),   $$
where $\mD(\lambda)=  \mathcal{D}^{b}({\rm{MHM}}( \mathbf{Gr} (k,N), \mathbb{Q}))^{1/2}$ and $\mD(\lambda')=  \mathcal{D}^{b}({\rm{MHM}}( \mathbf{Gr} (k',N), \mathbb{Q}))^{1/2}$ such that $\lambda=N-2k$ and $\lambda'=N-2k'$, and $p_{1},p_{2}$ are projections $\mathbf{Gr} (k,N) \times \mathbf{Gr} (k',N) \rightarrow \mathbf{Gr} (k,N), \mathbf{Gr} (k',N) $ respectively.

Regard ${\rm{IC}}_{C_{\lambda}}$ as an object in  $\mathcal{D}^{b}({\rm{MHM}}( \mathbf{Gr} (k,N) \times \mathbf{Gr} (k-1,N),\mathbb{Q}) )^{1/2}$, then $\mE(\lambda)$ and $\mF(\lambda)$ define functors $\Phi_{\mE(\lambda)}$ and $\Phi_{\mF(\lambda)}$, and the composition of functors are compatible with the convolution of corresponding kernels.

\subsubsection{Adjunction}
\begin{lemma}\label{L1}
	The left and right adjoints of $\Phi_{\mE(\lambda)}$ are given by $ \Phi_{\mF(\lambda)}\langle -\lambda \rangle$  and $ \Phi_{\mF(\lambda)}\langle \lambda \rangle$ respectively.
\end{lemma}
\begin{proof}
	By definition, $\Phi_{\mE(\lambda)}=(p_{2})_{\ast} p_{1}^{\ast} \langle d_{1} \rangle  $ and $\Phi_{\mF(\lambda)}=(p_{1})_{\ast} p_{2}^{\ast} \langle d_{2} \rangle  $, where $d_{1}=k-1,d_{2}=N-k$ are relative dimensions of $C_{\lambda} \rightarrow  \mathbf{Gr} (k,N), \mathbf{Gr} (k-1,N) $ respectively. Then $(\Phi_{\mE(\lambda)})_{R}= ((p_{2})_{\ast} p_{1}^{\ast} \langle d_{1} \rangle)_{R} =(p_{1})_{\ast}p^{!}_{2} \langle -d_{1} \rangle = (p_{1})_{\ast} p^{\ast}_{2}  \langle 2d_{2} -d_{1} \rangle = \Phi_{\mF(\lambda)}\langle \lambda \rangle. $ 
	The left adjoint can be calculated in a similar way.
\end{proof}

\subsubsection{$\mathfrak{sl}_{2}$-relation}
\begin{lemma}\label{L2}
	We have the following relations:
	\begin{enumerate}
		\item If $\lambda \leqslant 0$, then $$\mF(\lambda +1)\mE(\lambda+1) \cong \mE(\lambda-1) \mF(\lambda -1) \oplus_{[-\lambda]} {\rm{IC}}_{\Delta} \langle -d_{k} \rangle . $$
		\item If $\lambda \geqslant 0$, then $$\mE(\lambda -1)\mF(\lambda-1) \cong \mF(\lambda+1) \mE(\lambda +1) \oplus_{[\lambda]}  {\rm{IC}}_{\Delta} \langle -d_{k} \rangle. $$
	\end{enumerate}
	Here $\lambda=N-2k$, and $\Delta$ is the diagonal of the product $\mathbf{Gr} (k,N) \times \mathbf{Gr} (k,N)$. 
\end{lemma}

\begin{proof}
	For fixed $l \leqslant k$, the $GL_{N}$-orbits in  $\mathbf{Gr} (k,N) \times \mathbf{Gr} (l,N)$ are the strata $Z_{s}= \{ (V,V') | \dim V \cap V'=s  \}$ with $0 \leqslant s \leqslant k$. We have $\overline{ Z}_{s} =Z_{s} \cup  Z_{s+1} \cdots \cup Z_{k}.$ Each $\overline{Z}_{s}$ has a small resolution $\pi_{s}:P_{s} \rightarrow \overline{Z}_{s}$, where $P_{s} =   \{ (V,V',V'') \in \mathbf{Gr} (k,N) \times \mathbf{Gr} (l,N) \times \mathbf{Gr}(s,N) |V'' \subseteq  V \cap V' \}  $ and $\pi_{s}$ is the map forgetting $V''.$
	
	Now we prove the lemma for $\lambda=N-2k \geqslant 0$. By definition, the convolution  $\mF(\lambda+1) \mE(\lambda +1)$ is defined by  the following diagram
	\[
	\xymatrix{
		& \mathbf{Gr} (k,N) \times \mathbf{Gr} (k-1,N) \times \mathbf{Gr}(k,N)  \ar[dl]_{p_{12}} \ar[dr]^{p_{13}} \ar[d]^{p_{23}}
		&  \\	
		\mathbf{Gr} (k,N)\times  \mathbf{Gr} (k-1,N)
		&  \mathbf{Gr} (k-1,N) \times \mathbf{Gr} (k,N)
		& \mathbf{Gr} (k,N) \times \mathbf{Gr} (k,N).
	}
	\]
	we have 
	\begin{equation}
		\begin{split}
			\mF(\lambda+1) \mE(\lambda +1) &\cong (p_{13})_{\ast}(p^{\ast}_{12} ({\rm{IC}}_{C_{\lambda+1}} \langle -d_{k-1} \rangle )  \otimes p^{\ast}_{23}({\rm{IC}}_{C_{\lambda+1}} \langle -d_{k} \rangle )) \\
			& \cong  (p_{13})_{\ast}(p^{\ast}_{12}( \underline{\mathbb{Q}}_{ C_{\lambda+1}} \langle N-k \rangle ) \otimes  p^{\ast}_{23} ( \underline{\mathbb{Q}}_{ C_{\lambda+1}} \langle k-1 \rangle ) \\
			& \cong (p_{13})_{\ast}( \underline{\mathbb{Q}}_{ P_{k-1}} \langle N-1 \rangle ) \\
			& \cong   {\rm {IC}}_{ \overline{Z}_{k-1} }  \langle -d_{k} \rangle  .
		\end{split}
	\end{equation}
	
	Similarly, by definition, the convolution $\mE(\lambda-1) \mF(\lambda -1)$ is $(p_{13})_{\ast} ({\rm {IC}}_{ P' })  \langle -d_{k} \rangle  $, where $P'$ is the variety
	$ \{ (V, V',V'') \in  \mathbf{Gr} (k,N) \times \mathbf{Gr} (k+1,N) \times \mathbf{Gr}(k,N) \mid   V,V'' \subseteq V' \} $ and $p_{13}:\mathbf{Gr} (k,N) \times \mathbf{Gr} (k+1,N) \times \mathbf{Gr}(k,N) \rightarrow \mathbf{Gr} (k,N) \times \mathbf{Gr}(k,N)  $  is the map forgetting the second term. By \cite{CDK}, we have  $(p_{13})_{\ast} ({\rm {IC}}_{ P' }) \cong {\rm {IC}}_{ \overline{Z}_{k-1} } \oplus \bigoplus\limits_{[N-2k]} {\rm {IC}}_{\Delta}.  $ The proof is finished.
\end{proof}

\subsubsection{Divided power}
For general $r$, the divided powers $\mE^{(r)}$ and $\mF^{(r)}$ can be defined by the following correspondence.
\[
\xymatrix{
	& C^{r}_{\lambda}  \ar[dl]_{p_{1}} \ar[dr]^{p_{2}}
	&  \\	
	\mathbf{Gr} (k,N)
	& 
	& \mathbf{Gr} (k-r,N),
}
\]
where  $\lambda=N-2k+r$, $C^{r}_{\lambda} \subseteq \mathbf{Gr} (k,N) \times \mathbf{Gr} (k-r,N) $ consisting of $(V,V')$ such that $V' \subseteq V$, and $p_{1}$ and $p_{2}$ are natural maps forgetting $V'$ and $V$ respectively. The 1-morphisms of categorical action are defined by  
$$\mE^{(r)}(\lambda)= {\rm{IC}}_{C^{r}_{\lambda}} \langle -d_{k} \rangle,$$
$$ \mF^{(r)}(\lambda)= {\rm{IC}}_{C^{r}_{\lambda}} \langle -d_{k-r} \rangle.$$

By similar argument, the convolution $\mE^{(r)} \mE^{(s)}$ is defined by the following diagram 
\[
\xymatrix{
	& \mathbf{Gr} (k+r,N) \times \mathbf{Gr} (k,N) \times \mathbf{Gr}(k-s,N)  \ar[dl]_{p_{12}} \ar[dr]^{p_{13}} \ar[d]^{p_{23}}
	&  \\	
	\txt{$\mathbf{Gr} (k+r,N)$ \\ $\times$ \\ $\mathbf{Gr} (k,N)$}
	& \txt{ $\mathbf{Gr} (k,N)$ \\ $\times$ \\ $\mathbf{Gr} (k-s,N)$}
	& \txt{ $\mathbf{Gr} (k+r,N)$ \\ $\times$ \\ $\mathbf{Gr} (k-s,N)$} .
}
\]
We can see that $\mE^{(r)} \mE^{(s)} \cong (p_{13})_{\ast} ({\rm {IC}}_{ P'' })  \langle -d_{k+r} \rangle$, where $P''$ is the variety $\{ (V,V',V'')\in  \mathbf{Gr} (k+r,N) \times \mathbf{Gr} (k,N) \times \mathbf{Gr}(k-s,N)  \mid V'' \subseteq V' \subseteq V \}.$  The restriction of $p_{13}$ on $P''$ is a fiber bundle whose fiber is isomorphic to $\mathbf{Gr}(r,r+s)$, and $p_{13}(P'') \cong C^{r+s}$. Hence  $\mE^{(r)} \mE^{(s)} \cong \bigoplus\limits_{\left[\begin{matrix} r+s \\ s \end{matrix}\right] } \mE^{(r+s)}. $

\subsubsection{Action of nil affine Hecke}\label{3.2.4}
At the level of constructible sheaves, the action of nil affine Hecke algebra is well known, which can be lifted to mixed Hodge modules. (One can see an explanation of this action in Section \ref{4.3}.) Since $H^{2,0}(C_{\lambda})=H^{0,2} (C_{\lambda})=0 $, the Hom space $ {\rm{IC}}_{C_{\lambda}} \rightarrow {\rm{IC}}_{C_{\lambda}}\langle 2 \rangle
$ can be identified with $H^{1,1}( C_{\lambda})$, thus the morphism $ X(\lambda):  {\rm{IC}}_{C_{\lambda}} \rightarrow {\rm{IC}}_{C_{\lambda}}[2]$ at the level of constructible sheaves can be lifted to a morphism $ X(\lambda):  {\rm{IC}}_{C_{\lambda}} \rightarrow {\rm{IC}}_{C_{\lambda}}\langle 2\rangle$.  The morphism $T(\lambda)$ can be defined in a similar way. The fact that they satisfy the nil Hecke relations follows immediately from the fact that these relations hold at the level of constructible sheaves.

\subsection{Equivalence}\label{3.3}

We assume  that $k \leqslant N-k$. Recall that   $\mathbf{Gr} (k,N) \times \mathbf{Gr} (N-k,N)$  has a stratification $\cup_{0 \leqslant s \leqslant k} Z_{s}$. The Rickard complex $ \Theta=(\Theta^{-s} \langle s \rangle , d^{s})_{s}$ is defined as follows:
\begin{enumerate}
	\item For $0 \leqslant s \leqslant k$, $\Theta^{s} = \mF^{(N-k-s)} \mE^{(k-s)}$. Otherwise, $\Theta^{s}=0$.
	\item The differential is defined by the composition
	$$\mF^{(N-k-s)} \mE^{(k-s)} \langle -s \rangle \rightarrow \mF^{(N-k-s)} \mF \mE \mE^{(k-s)}  \langle N-3s+1 \rangle\rightarrow \mF^{(N-k-s+1)} \mE^{(k-s+1)} \langle -s+1 \rangle, $$
	where the first map is given by adjunction and the second map is given by the composition of two projections.
\end{enumerate}

The Rickard complex defines an equivalence $\mathcal{T}$ between the categories $\mathcal{D}^{b}({\rm{MHM}}( \mathbf{Gr} (k,N), \mathbb{Q}))^{1/2}$ and $\mathcal{D}^{b}({\rm{MHM}}( \mathbf{Gr} (N-k,N), \mathbb{Q}))^{1/2}$. The Rickard complex can be described by a certain kernel as follows. 

Let $j:Z_{0} \rightarrow  \mathbf{Gr} (k,N) \times \mathbf{Gr} (N-k,N)$ be the inclusion. Then $j_{\ast} ( {\rm{IC}}_{Z_{0}}  )$ defines  By \cite{CDK}, the weight filtration of $j_{\ast} ( {\rm{IC}}_{Z_{0}}  ) $ is given by $$gr^{W}_{s} (j_{\ast} ( {\rm{IC}}_{Z_{0}}  ) )\cong   {\rm{IC}}_{\overline{Z}_{s}}  (-\frac{s}{2})  \cong   \Theta^{s}\langle d_{k} \rangle (-\frac{s}{2})  $$ for $0 \leqslant s \leqslant k$ and $gr^{W}_{s} (j_{\ast} ( {\rm{IC}}_{Z_{0}}  ) )\cong  0$ for $s > k $. Here $gr^{W}_{s} (j_{\ast} ( {\rm{IC}}_{Z_{0}}  ) )\cong   {\rm{IC}}_{\overline{Z}_{s}}  (-\frac{s}{2})$ follows from \cite[8.9]{CDK}  and  ${\rm{IC}}_{\overline{Z}_{s}}  (-\frac{s}{2})  \cong   \Theta^{s}\langle d_{k} \rangle (-\frac{s}{2})$ follows by the same argument as Lemma \ref{L2}.

The increasing weight filtration of  $(j_{\ast} ( {\rm{IC}}_{Z_{0}}  ) )$ implies that  $j_{\ast} ( {\rm{IC}}_{Z_{0}}  ) )$ is isomorphic to the iterated cone of
$$  gr^{W}_{k}(j_{\ast} ( {\rm{IC}}_{Z_{0}}  ) ) [-k] \rightarrow   gr^{W}_{k-1}(j_{\ast} ( {\rm{IC}}_{Z_{0}}  ) ) [-k+1] \cdots \rightarrow gr^{W}_{1}(j_{\ast} ( {\rm{IC}}_{Z_{0}}  ) ) [-1]  \rightarrow gr^{W}_{0}(j_{\ast} ( {\rm{IC}}_{Z_{0}}  ) ,$$
whose $s$-th term is isomorphic to $\Theta^{s} \langle d_{k}-s \rangle$. 

We claim that the Hom space $\Hom ({\rm{IC}}_{Z_{s+1}} \langle -1 \rangle  ,{\rm{IC}}_{Z_{s}}  )$ is of dimension $1$, then the non split complex above is unique. By the same argument as \cite[8.12]{CDK}, after applying the adjunction and $\mathfrak{sl}_{2}$-relation,  we can decompose the Hom space as a direct sum of $\Hom^{\ast} ( Id_{\mu},Id_{\mu}) $ for various $\mu$  and $\ast \leqslant 0$ (with only one term has $\ast=0$). The claim follows from the fact that $\Hom^{<0} ( Id_{\mu},Id_{\mu} )=0 $ and $\Hom ( Id_{\mu},Id_{\mu}) =H^{0}(\mathbf{Gr} (l,N) ) =\mathbb{Q}$ (with $\mu=N-2l$). In particular, the argument above implies that $(j_{\ast} ( {\rm{IC}}_{Z_{0}}  ) )$ is isomorphic to $\Theta$ up to $\langle d_{k} \rangle$.

In a similar way, one can study $j_{\ast} ( {\rm{IC}}_{Z_{0}}  ) ) $ and show that it defines the inverse of $\mathcal{T}$ up to $\langle d_{k} \rangle$.

\section{Mixed Hodge modules on quivers}

Let $Q=(Q_{0},Q_{1},s,t)$ be a quiver such that $Q_{0}$ is the set of vertices, $Q_{1}$ is the set of arrows and $s,t: Q_{1} \rightarrow Q_{0}$ are maps taking the source and target of arrows respectively.

For dimension vectors $\nu, \omega \in \mathbb{N}Q_{0}$, let $\mathbf{E}_{\nu,\omega}$ be the affine space 
$$ \mathbf{E}_{\nu,\omega}= \mathbf{E}_{\nu,\omega,Q}= \bigoplus\limits_{e \in Q_{1}} \Hom(\mathbb{C}^{\nu_{s(e)}} ,\mathbb{C}^{\nu_{t(e)}} ) \oplus \bigoplus\limits_{i \in Q_{0}} \Hom(\mathbb{C}^{\nu_{i}} ,\mathbb{C}^{\omega_{i}} ) . $$
The algebraic group $\mathbf{G}_{\nu}= \prod_{ i \in Q_{0}} GL(\nu_{i})$ acts on it by composition $$g \cdot (x_{e}, y_{i})_{e \in Q_{1}, i \in Q_{0}} = (g_{t(e)} x_{e} g_{s(e)}^{-1} , y_{i}g^{-1}_{i} )_{e \in Q_{1}, i \in Q_{0}}, $$ and the torus $\mathbb{T}= \mathbb{G}^{Q_{1}}_{m}$ acts on it by scaling $$t \cdot  (x_{e}, y_{i})_{e \in Q_{1}, i \in Q_{0}} = (t_{e}x_{e},y_{i} )_{e \in Q_{1}, i \in Q_{0}}.$$
We denote the equivariant derived category $\mathcal{D}^{b}_{ \mathbf{G}_{\nu} \times \mathbb{T} }({\rm{MHM}}( \mathbf{E}_{\nu,\omega}, \mathbb{Q}))^{1/2}$ with square root of the Tate twist by $\mD(\nu,\omega)$.

\subsection{Fourier transform}

Let $Q'$ be the quiver obtained from $Q$ by reversing an arrow $e$. We denote by $\bar{e}$ the  reversed arrow in $Q'$. Following \cite[10.4]{Achar} and \cite{wang2015new}, there is a derived equivalence 
$$\FL_{e} :  \mathcal{D}^{b}_{ \mathbf{G}_{\nu} \times 
	\mathbb{T} }({\rm{MHM}}( \mathbf{E}_{\nu,\omega,Q}, \mathbb{Q})) \rightarrow \mathcal{D}^{b}_{ \mathbf{G}_{\nu} \times \mathbb{T}' }({\rm{MHM}}( \mathbf{E}_{\nu,\omega,Q'}, \mathbb{Q})) \cong \mathcal{D}^{b}_{ \mathbf{G}_{\nu} \times \mathbb{T}' }({\rm{MHM}}( \mathbf{E}_{\nu,\omega,Q'}, \mathbb{Q})),$$
where the first $\mathcal{D}^{b}_{ \mathbf{G}_{\nu} \times \mathbb{T}' }({\rm{MHM}}( \mathbf{E}_{\nu,\omega,Q'}, \mathbb{Q}))$ carries the $\mathbb{T}' =\mathbb{G}^{Q'_{1}}_{m}$- equivariant structure given by the action defined by $t \cdot x= (t^{-1}_{\bar{e}} x_{\bar{e}} , t_{e'}x_{e'} )_{e' \neq e \in Q'_{1}} $, and the second  $\mathcal{D}^{b}_{ \mathbf{G}_{\nu} \times \mathbb{T}' }({\rm{MHM}}( \mathbf{E}_{\nu,\omega,Q'}, \mathbb{Q}))$ carries the $\mathbb{T}'$- equivariant structure given by the action defined by $t \cdot x= ( t_{e}x_{e} )_{e \in Q'_{1}} $. With this equivalence, we can see that $\mathcal{D}^{b}_{ \mathbf{G}_{\nu} \times \mathbb{T} }({\rm{MHM}}( \mathbf{E}_{\nu,\omega}, \mathbb{Q}))^{1/2}$ is independent on the choice of the orientations of the quiver.

\begin{remark}
	If we use Fourier-Laumon transforms as \cite[10.4]{Achar}, there is a discrepancy of Tate twists in \cite[Theorem 10.4.5]{Achar}. In order to make the Fourier transform commutes with the induction functor, here we add a normalization $\langle d \rangle $ to the Fourier transform $\FL: \mathcal{D}^{b}_{ 
		\mathbb{G}_{m} }({\rm{MHM}}( E, \mathbb{Q})) \rightarrow \mathcal{D}^{b}_{  
		\mathbb{G}_{m} }({\rm{MHM}}( E^{\vee}, \mathbb{Q}))$ defined in \cite{wang2015new}, where $E \rightarrow X$ is a vector bundle of rank $d$. By a similar argument of \cite[Theorem 10.4.5]{Achar}, we can show this normalized transform commutes with induction.
\end{remark}

\subsection{Localization}

For a given quiver $Q$, let $\bar{Q}$ be its double quiver. More precisely, $\bar{Q}_{0}=Q_{0}$ and $\bar{Q}_{1}= \{ e, \bar{e} \mid e\in Q_{1}\}$.
The cotangent space $\mathbf{E}_{\nu,\omega,\bar{Q}}$ of $ \mathbf{E}_{\nu,\omega,Q}$ is given by 
$$ \bigoplus\limits_{e \in Q_{1}} \Hom(\mathbb{C}^{\nu_{s(e)}} ,\mathbb{C}^{\nu_{t(e)}} )  \oplus \Hom(\mathbb{C}^{\nu_{s(\bar{e})}} ,\mathbb{C}^{\nu_{t(\bar{e})}} ) \oplus \bigoplus\limits_{i \in Q_{0}} \Hom(\mathbb{C}^{\nu_{i}} ,\mathbb{C}^{\omega_{i}} )   \oplus \Hom(\mathbb{C}^{\omega_{i}} ,\mathbb{C}^{\nu_{i}} ).$$
We denote an element of $\mathbf{E}_{\nu,\omega,\bar{Q}}$  by $(x,\bar{x},y,z)$ with $x\in \bigoplus\limits_{e \in Q_{1}} \Hom(\mathbb{C}^{\nu_{s(e)}} ,\mathbb{C}^{\nu_{t(e)}} )$, $\bar{x} \in \bigoplus\limits_{e \in Q_{1}} \Hom(\mathbb{C}^{\nu_{s(\bar{e})}} ,\mathbb{C}^{\nu_{t(\bar{e})}} )$, $y \in \bigoplus\limits_{i \in Q_{0}} \Hom(\mathbb{C}^{\nu_{i}} ,\mathbb{C}^{\omega_{i}} )$ and $z \in \bigoplus\limits_{i \in Q_{0}} \Hom(\mathbb{C}^{\omega_{i}} ,\mathbb{C}^{\nu_{i}} )$.

\begin{definition}
	\begin{enumerate}
		\item     We say an element $(x,\bar{x},y,z)$ of $\mathbf{E}_{\nu,\omega,\bar{Q}}$ is stable if there is no nonzero proper $(x,\bar{x})$-stable subspace  contained in the kernel of $y$.  That is, if a subspace $\mathbf{S} \subseteq \bigoplus\limits_{i \in Q_{0}} \mathbb{C}^{\nu_{i}}$ is  $(x,\bar{x})$-invariant and contained in the kernel of $y$, then we must have $\mathbf{S}=0$. For any $Z \subseteq \mathbf{E}_{\nu,\omega,\bar{Q}}$, we denote its subset of stable points by $Z^{s}$.
		\item  Let $\mathcal{N}_{\nu,\omega}$ be the full subcategory of $\mD(\nu,\omega)$ whose objects have underlying constructible sheaves with singular supports contained in the complement of $\mathbf{E}^{s}_{\nu,\omega,\bar{Q}}$.
	\end{enumerate}
\end{definition}

Since the Fourier transforms do not change singular support, we can see that $\mathcal{N}_{\nu,\omega}$ is independent on the choice of the orientation of the quiver.

When $i$ is a source, the space has a stratification $ \mathbf{E}_{\nu,\omega,Q}= \bigcup\limits_{0 \leqslant s \leqslant \nu_{i}}  \mathbf{E}_{\nu,\omega,i,s}$, where 
$$ \mathbf{E}_{\nu,\omega,i,s}= \{ x \in  \mathbf{E}_{\nu,\omega,Q} \mid  \dim \ker x(i) =s \}. $$
Here $x(i)= y_{i} \oplus_{s(e)=i}x_{e} : \mathbb{C}^{\nu_{i}} \rightarrow  \mathbb{C}^{\omega_{i}} \bigoplus\limits_{s(e)=i} \mathbb{C}^{\nu_{t(e)}}$ is the linear map given by arrows with source $i$. Denote the union $\bigcup\limits_{s' \geqslant s }\mathbf{E}_{\nu,\omega,i,s'} $ by $\mathbf{E}_{\nu, \omega,i, \geqslant s}$. Let $\mathcal{N}_{\nu,\omega,i}$ be the full subcategory of $\mD(\nu,\omega)$ whose objects have underlying constructible sheaves supports contained in $\mathbf{E}_{\nu, \omega,i, \geqslant 1}$. 

If $L$ is a constructible sheaf  supported on $\mathbf{E}_{\nu, \omega,i, \geqslant 1}$, then any element $(x,\bar{x},y,z)$ of its singular support is contained in $T^{\ast} \mathbf{E}_{\nu, \omega,i, \geqslant 1}$. Thus the kernel of $x(i)$ is a nonzero $(x,\bar{x})$-invariant subspace such that $(x,\bar{x},y,z)$ is unstable. In particular, the subcategory $\mathcal{N}_{\nu,\omega,i}$ is contained in $\mathcal{N}_{\nu,\omega}$.

Since both $\mathcal{N}_{\nu,\omega}$ and $\mathcal{N}_{\nu,\omega,i}$ are thick subcategories, one can consider the Verdier quotients of $\mD(\nu,\omega)$ with respect to the these subcategories and denote them by $\mD(\nu,\omega)/ \mathcal{N}_{\nu,\omega,i} $  and $\mD(\nu,\omega)/ \mathcal{N}_{\nu,\omega} .$ There are natural localization functors 
$$   \mD(\nu,\omega) \rightarrow \mD(\nu,\omega)/ \mathcal{N}_{\nu,\omega,i} \rightarrow \mD(\nu,\omega)/ \mathcal{N}_{\nu,\omega} .$$

\subsection{Categorical action}\label{4.3}

When $i$ is a source, let $j_{\nu}: \mathbf{E}_{\nu,\omega,i,0} \rightarrow \mathbf{E}_{\nu,\omega,Q}$ be the open embedding. We have the follwoing equivalence induced by $j_{\nu}$, 
$$  \mD(\nu,\omega)/\mathcal{N}_{\nu,\omega,i} \xrightarrow{j^{\ast}_{\nu}} \mathcal{D}^{b}_{ \mathbf{G}_{\nu} \times \mathbb{T} }({\rm{MHM}}( \mathbf{E}_{\nu,\omega,i,0}, \mathbb{Q}))^{1/2} . $$

Let $\dot{Q}$ be the quiver obtained from $Q$ by removing the vertex $i$. For $\nu \in \mathbb{N}Q_{0}$, we denote its projection on $\mathbb{N} \dot{Q}_{0}$ by $\dot{\nu}$. We  define 
$$ \mathbf{E}_{\dot{\nu},\dot{\omega}}= \bigoplus\limits_{e \in Q_{1},s(e) \neq i} \Hom(\mathbb{C}^{\nu_{s(e)}} ,\mathbb{C}^{\nu_{t(e)}} ) \oplus \bigoplus\limits_{j \in Q_{0},j \neq i} \Hom(\mathbb{C}^{\nu_{j}} ,\mathbb{C}^{\omega_{j}} ). $$
We also adapt the similar notation $(\dot{x},\dot{y}) \in \mathbf{E}_{\dot{\nu},\dot{\omega}}$ for the projection of $(x,y) \in  \mathbf{E}_{\nu,\omega,Q}$. The algebraic group  $\mathbf{G}_{\dot{\nu}}= \prod_{ j \in Q_{0},j \neq i} GL(\nu_j)$ acts on $\mathbf{E}_{\dot{\nu},\dot{\omega}}$ by composition. The torus $\mathbb{T}= \mathbb{G}^{Q_{1}}_{m}$ acts as follows:
\begin{enumerate}
	\item For  $e\in \dot{Q}_{1}$, $t_{e} \in \mathbb{G}_{m}$ acts by scaling.
	\item For $e \in Q_{1}$ with $s(e)=i$, $t_{e} \in \mathbb{G}_{m}$ acts trivially.
\end{enumerate}
Then there is a $GL(\nu_{i})$-principal bundle $\phi_{i,\nu}: \mathbf{E}_{\nu,\omega,i,0} \rightarrow \mathbf{E}_{\dot{\nu},\dot{\omega}} \times \mathbf{Gr}(\nu_{i},\tilde{\nu}_{i})$, which sends $(x,y)$ to $(\dot{x}, \dot{y}, {\rm{Im}} x(i))$. Here $\tilde{\nu}_{i}= \sum\limits_{e \in Q_{1}, s(e)=i} \nu_{t(e)} + \omega_{i}$. In particular, we have an equivalence $$ \mathcal{D}^{b}_{ \mathbf{G}_{\nu} \times \mathbb{T} }({\rm{MHM}}( \mathbf{E}_{\nu,\omega,i,0}, \mathbb{Q}))^{1/2}  \cong  \mathcal{D}^{b}_{ \mathbf{G}_{\dot{\nu}} \times \mathbb{T} }({\rm{MHM}}( \mathbf{E}_{\dot{\nu},\dot{\omega}} \times  \mathbf{Gr}(\nu_{i},\tilde{\nu}_{i}), \mathbb{Q}))^{1/2} , $$ 
which is induced by $\phi_{i,\nu}$ and denoted by $(\phi_{i,\nu})_{\flat}$. Here the action of  $\mathbf{G}_{\dot{\nu}}$ and on $\mathbf{Gr}(\nu_{i},\tilde{\nu}_{i})$ is induced from its action on $\bigoplus\limits_{s(e)=i} \mathbb{C}^{\nu_{t(e)}}$. The torus $\mathbb{T}$ acts naturally on $\mathbf{Gr}(\nu_{i},\tilde{\nu}_{i})$ such that $\phi_{i,\nu}$ is $\mathbb{T}$-equivariant.

Assume that $\nu=\nu'+i$. Following \ref{S3.2}, we can define the following functors $\mE_{i}$ and $\mF_{i}$  providing categorical $\mathfrak{sl}_{2}$-action via the equivalences above,
$$ \mE_{i}: \mD(\nu,\omega)/\mathcal{N}_{\nu,\omega,i} \rightarrow \mD(\nu',\omega)/\mathcal{N}_{\nu',\omega,i}, $$
$$ \mF_{i}: \mD(\nu',\omega)/\mathcal{N}_{\nu',\omega,i} \rightarrow \mD(\nu,\omega)/\mathcal{N}_{\nu,\omega,i}. $$
By \cite[Section 4]{Web19}, the functors above preserve $\mathcal{N}_{\nu,\omega}$ and induce
$$ \mE_{i}: \mD(\nu,\omega)/\mathcal{N}_{\nu,\omega} \rightarrow \mD(\nu',\omega)/\mathcal{N}_{\nu',\omega}, $$
$$ \mF_{i}: \mD(\nu',\omega)/\mathcal{N}_{\nu',\omega} \rightarrow \mD(\nu,\omega)/\mathcal{N}_{\nu,\omega}. $$
Similarly, we can define functors $\mE_{i}^{(r)}$ and $\mF^{(r)}_{i}$.

The functor $\mF^{(r)}_{i}$ can be also defined by Lusztig's induction functor. For $\bV=\bV'' \oplus \bV'$ such that $\bV= \bigoplus\limits_{i \in Q_{0}} \mathbb{C}^{\nu_{i}}$, $\bV''= \bigoplus\limits_{i \in Q_{0}} \mathbb{C}^{\nu''_{i}}$ and $\bV'= \bigoplus\limits_{i \in Q_{0}} \mathbb{C}^{\nu'_{i}}$, let $\bE''= \{(x,y,\mathbf{U} )\mid  (x,y) \in \bE_{\nu,\omega},\mathbf{U} \subseteq \bV, \dim \mathbf{U} = \nu',x(\mathbf{U}) \subseteq \mathbf{U}\} $ and $\bE' = \{ (x,y,\mathbf{U},\rho_{1},\rho_{2} ) \mid  (x,y,\mathbf{U} ) \in \bE'', \rho_{1}: \bV/\mathbf{U}\cong \bV'', \rho_{2} : \mathbf{U} \cong \bV'\} $. The algebraic group $\mathbf{G}_{\nu} \times \mathbf{G}_{\nu''} \times \mathbf{G}_{\nu'} $ acts on $\bE'$  by $(g,g_{1},g_{2}) \cdot (x,y,\mathbf{U},\rho_{1},\rho_{2} )= (g \cdot (x,y), g \mathbf{U}, g_{1} \rho_{1} g^{-1}, g_{2} \rho_{2} g^{-1}) $. Consider the following diagram
$$   \bE_{\nu'',0} \times \bE_{\nu',\omega} \xleftarrow{p_{1}} \bE' \xrightarrow{p_{2}} \bE'' \xrightarrow{p_{3}} \bE_{\nu,\omega},  $$
where $p_{1}(x,y,\mathbf{U},\rho_{1},\rho_{2} )   = (\rho^{\ast}_{1}(x |_{ \bV/\mathbf{U} } ),  \rho^{\ast}_{2}((x,y) |_{ \mathbf{U}\oplus \mathbf{W} } ) ) $, $p_{2} (x,y,\mathbf{U},\rho_{1},\rho_{2} ) = (x,y,\mathbf{U})$ and $p_{3}(x,y,\mathbf{U})=(x,y)$. One can see that $p_{1}$ is  $\mathbf{G}_{\nu} \times \mathbf{G}_{\nu''} \times \mathbf{G}_{\nu'} \times \mathbb{T}$-equivariant with the trivial $\mathbf{G}_{\nu}$-action and diagonal $\mathbb{T}$-action on $ \mathbf{E}_{\nu'',0} \times \mathbf{E}_{\nu',\omega}$, $p_{2}$ is a $\mathbf{G}_{\nu''} \times \mathbf{G}_{\nu'}$-principal bundle and $p_{3}$ is $\mathbf{G}_{\nu} \times \mathbb{T}$-equivariant and proper. Lusztig's induction functor is defined as follows
$$  \mathbf{Ind}^{\nu}_{\nu'',\nu'}: \mathcal{D}^{b}_{ \mathbf{G}_{\nu''} \times \mathbb{T} }({\rm{MHM}}( \mathbf{E}_{\nu'',0}, \mathbb{Q}))^{1/2}   \times \mD(\nu',\omega) \rightarrow \mD(\nu,\omega) ,$$
$$ \mathbf{Ind}^{\nu}_{\nu'',\nu'}(A \boxtimes B)=    (p_{3})_{\ast}(p_{2})_{\flat}p^{\ast}_{1}  \mathbf{Infl}^{\mathbf{G}_{\nu}}\mathbf{For}^{\mathbb{T}\times \mathbb{T}}_{\mathbb{T} }(A \boxtimes B) \langle d_{1} -d_{2} \rangle, $$
where $d_{1}$ and $d_{2}$ are relative dimensions of $p_{1}$ and $p_{2}$ respectively.
Assume $\nu''=ri$ and take $A$ be the constant mixed Hodge module on $\bE_{ri,0} \cong pt$, then $\mathbf{Ind}^{\nu}_{\nu'',\nu'}(A \boxtimes -)$ defines a functor $ \mD(\nu',\omega) \rightarrow \mD(\nu,\omega) $, which is denoted by $\tilde{\mF}^{(r)}_{i}.$

When $i$ is a source, it is easy to see that $\tilde{\mF}^{(r)}_{i}(\mathcal{N}_{\nu',\omega,i}) \subseteq  \mathcal{N}_{\nu,\omega,i}$ and $\tilde{\mF}^{(r)}_{i}(\mathcal{N}_{\nu',\omega}) \subseteq  \mathcal{N}_{\nu,\omega}$. We claim that $\tilde{\mF}^{(r)}_{i}$ induces a functor $\tilde{\mF}^{(r)}_{i}:\mD(\nu',\omega)/\mathcal{N}_{\nu',\omega,i} \rightarrow \mD(\nu,\omega)/\mathcal{N}_{\nu,\omega,i}  ,$ which is isomorphic to $\mF^{(r)}_{i}$. Indeed, we have the following commutative diagram
\[
\xymatrix{
	\bE_{\nu',\omega} & \bE' \ar[l]_{p_{1}} \ar[r]^{p_{2}}	& \bE'' \ar[r]^{p_{3}} & \bE_{\nu,\omega}  \\	
	\bE_{\nu',\omega,i,0} \ar[u]^{j_{\nu'}} \ar[d]_{\phi_{i,\nu'}}
	&   \bE'_{i,0}  \ar[l]_{p_{1}} \ar[r]^{p_{2}} \ar[d]_{\phi'} \ar[u]^{j'} &  \bE''_{i,0} \ar[d]_{\phi''} \ar[u]^{j''} \ar[r]^{p_{3}}  &  \bE_{\nu,\omega,i,0} \ar[u]_{j_{\nu}} \ar[d]^{\phi_{i,\nu}} \\
	\mathbf{E}_{\dot{\nu},\dot{\omega}} \times  \mathbf{Gr}(\nu'_{i},\tilde{\nu}_{i})& \mathbf{E}_{\dot{\nu},\dot{\omega}} \times  \mathbf{Fl}(\nu'_{i},\nu_{i},\tilde{\nu}_{i})  \ar[l]_{q_{1}} \ar[r]^{=} & \mathbf{E}_{\dot{\nu},\dot{\omega}} \times  \mathbf{Fl}(\nu'_{i},\nu_{i},\tilde{\nu}_{i}) \ar[r]^{q_{2}} &  \mathbf{E}_{\dot{\nu},\dot{\omega}} \times  \mathbf{Gr}(\nu_{i},\tilde{\nu}_{i}) ,
}
\]
where $\bE''_{i,0}= (p_{3})^{-1} ( \bE_{\nu,\omega,i,0}) $, $\bE'_{i,0}=(p_{2})^{-1} (\bE''_{i,0})$, and $\phi',\phi''$ send  $ (x,y,\mathbf{U},\rho_{1},\rho_{2}),(x,y,\mathbf{U})$ to $(\dot{x}, \dot{y}, {\rm{Im}} x(i)|_{\mathbf{U}} ,{\rm{Im}} x(i))$ respectively. By base change and diagram chasing, we can see that $\mF^{(r)}_{i}$ can be defined by induction functor.

In particular, the $r$-times composition of $\mF_{i}$ is isomorphic to $\mathbf{Ind}^{\nu}_{ri,\nu'}( L_{i,i,\cdots,i}\boxtimes -)$, where $L_{i,i,\cdots,i}$ is the (shifted) cohomology of the complete flag variety of $GL_{r}$.  Notice that if the quiver is of type $A_{1}$, $\mathbf{E}_{\dot{\nu},\dot{\omega}}$ is a point. Following \cite{VV11}, the self-extension algebra of the underlying constructible sheaf of $L_{i,i,\cdots,i}$ satisfies the nil affine Hecke relation, which provides  the action of nil affine Hecke algebra at the level of constructible sheaves in \ref{3.2.4}.

Following the idea of \cite[Theorem 3.1]{Web19} and \cite{fang2023lusztig}, we can also prove the following lemma.
\begin{lemma}  
	When $i \neq j$, the functors $\mE^{(r)}_{i}$ and $\mF^{(s)}_{j}$ commute.
\end{lemma}

\subsection{The equivalence $T_{i}$}
In this section, we study the equivalence $T_{i}$ and its relation with categorical action $\mF^{(m)}_{j}$ for $ i \neq j$.

Take $\nu,\nu' \in \mathbb{N}Q_{0}$ such that $\nu'_{j} =\nu_{j}$ for $j \neq i$ and $\nu'_{i}+\nu_{i}=\tilde{\nu}_{i}$. By base change, the equivalence in \ref{3.3} induces a equivalence 
$$ T_{i}: \mathbf{E}_{\dot{\nu},\dot{\omega}} \times  \mathbf{Gr}(\nu_{i},\tilde{\nu}_{i}) \rightarrow \mathbf{E}_{\dot{\nu},\dot{\omega}} \times  \mathbf{Gr}(\nu'_{i},\tilde{\nu}_{i}). $$
With the equivalences in \ref{4.3}, we get a equivalence
$$\mD(\nu,\omega)/\mathcal{N}_{\nu,\omega,i} \rightarrow \mD(\nu',\omega)/\mathcal{N}_{\nu',\omega,i}.  $$
Assume $A$ belongs to $\mathcal{N}_{\nu,\omega}$, then by \ref{3.3}, $T_{i}(A)$ is isomorphic to the iterated cone of objects of the form $\mF_{i}^{(\tilde{\nu}_{i} -\nu_{i}-s )}\mE^{(\nu_{i}-s)}_{i} A$. Since $\mF_{i}$ and $\mE_{i}$ preserve $\bigcup\limits_{\nu}\mathcal{N}_{\nu,\omega}$, one can see that $T_{i}(A)$ belongs to $\mathcal{N}_{\nu',\omega}$. Thus $T_{i}$ induces a functor
$$ T_{i} :\mD(\nu,\omega)/\mathcal{N}_{\nu,\omega} \rightarrow \mD(\nu',\omega)/\mathcal{N}_{\nu',\omega}. $$
Since the inverse of the equivalence $T_{i}$ can also constructed from the categorical action, by a similar argument, we can see that $T^{-1}_{i}$ also induces a functor 
$$ T^{-1}_{i} :\mD(\nu',\omega)/\mathcal{N}_{\nu',\omega} \rightarrow \mD(\nu,\omega)/\mathcal{N}_{\nu,\omega}. $$
In particular, we can see that $T_{i} :\mD(\nu,\omega)/\mathcal{N}_{\nu,\omega} \rightarrow \mD(\nu',\omega)/\mathcal{N}_{\nu',\omega}$ is an equivalence.

With the explicit description of $\mathcal{T}$ in \ref{3.3}, we can describe the equivalence $T_{i}$ as follows. Consider the following commutative diagram
\[
\xymatrix{
	& Z_{\nu,\nu'}
	\ar[dl]_{pr_{1}} \ar[dr]^{pr_{2}}
	&  \\	
	\bE_{\nu,\omega,i,0}
	&  
	& \bE_{\nu',\omega,i,0},
}
\]
where $Z_{\nu,\nu'}$ consists of  $ (x,y,x',y') \in\bE_{\nu,\omega} \times \bE_{\nu',\omega} $ such that $x_{e}=x'_{e}$ for $s(e) \neq i$ and $y_{j}=y'_{j}$ for $j \neq i$, $x(i) \oplus x'_{i} :  \mathbb{C}^{\nu_{i}} \oplus \mathbb{C}^{\nu'_{i}} \rightarrow   \mathbb{C}^{\omega_{i}} \bigoplus\limits_{s(e)=i} \mathbb{C}^{\nu_{t(e)}}$ is invertible. The algebraic group $GL(\nu_{i})\times \mathbf{G}_{\dot{\nu}} \times GL(\nu'_{i})$ acts naturally on $Z_{\nu,\nu'}$ by composition. Let $\tilde{T}_{i}$ be the functor defined by the following composition
\begin{equation}
	\begin{split}
		\mD(\nu,\omega)/\mathcal{N}_{\nu,\omega,i} & \xrightarrow{(j_{\nu})^{\ast}}   \mathcal{D}^{b}_{ \mathbf{G}_{\nu} \times \mathbb{T} }({\rm{MHM}}( \mathbf{E}_{\nu,\omega,i,0}, \mathbb{Q}))^{1/2} \\
		& \xrightarrow{ \mathbf{For}^{GL(\nu_{i})}(pr_{2})_{\ast}(pr_{1})^{\ast} \mathbf{Infl}^{GL(\nu'_{i})}\langle \nu_{i} \nu'_{i} -\nu^{2}_{i}+ (\nu'_{i})^{2} \rangle }  \mathcal{D}^{b}_{ \mathbf{G}_{\nu'} \times \mathbb{T} }({\rm{MHM}}( \mathbf{E}_{\nu',\omega,i,0}, \mathbb{Q}))^{1/2}\\
		& \xrightarrow{ (j_{\nu'})_{\ast} } \mD(\nu,\omega)/\mathcal{N}_{\nu',\omega,i},
	\end{split}
\end{equation}
then one can identify $\tilde{T}_{i}$ with $T_{i}$ as functors $\mD(\nu,\omega)/\mathcal{N}_{\nu,\omega,i} \rightarrow \mD(\nu',\omega)/\mathcal{N}_{\nu',\omega,i}$ with the equivalences in \ref{4.3}. Indeed, one has the following commutative diagram
\[
\xymatrix{
	\bE_{\nu,\omega,i,0}  \ar[d]^{\phi_{\nu,i}} & Z_{\nu,\nu'} \ar[l]_{pr_{1}} \ar[r]^{pr_{2}} \ar[d]^{\phi_{\nu,\nu'}}
	\ar[l]_{pr_{1}} \ar[r]^{pr_{2}}
	&  \bE_{\nu',\omega,i,0}   \ar[d]^{\phi_{\nu',i}}
	\\
	\mathbf{E}_{\dot{\nu},\dot{\omega}} \times  \mathbf{Gr}(\nu_{i},\tilde{\nu}_{i})
	& \mathbf{E}_{\dot{\nu},\dot{\omega}} \times Z_{0} \ar[l]_{p_{1}} \ar[r]^{p_{2}} & \mathbf{E}_{\dot{\nu},\dot{\omega}} \times  \mathbf{Gr}(\nu'_{i},\tilde{\nu}_{i}),
}
\]
where $\phi_{\nu,\nu'}$ is the principal $GL(\nu_{i}) \times GL(\nu'_{i})$-bundle sending $(x,y,x',y')$ to $(\dot{x}=\dot{x}',\dot{y}=\dot{y}', {\rm{Im}} x(i), {\rm{Im}} x'(i))$. In particular, $\tilde{T}_{i}$ induces a functor  $\mD(\nu,\omega)/\mathcal{N}_{\nu,\omega} \rightarrow \mD(\nu',\omega)/\mathcal{N}_{\nu',\omega}$, which is an equivalence.

\subsubsection{The functor $\mF^{(m)}_{ij}$}\label{4.4.1}

We fix $i \neq j \in Q_{0}$ and assume that there are $n=a_{i,j}$ arrows from $i$ to $j$. The moduli space of quiver representations with dimension vector $ni+j$ is the affine space 
$$ \bE_{ ni+j}= \oplus_{s=1}^{n} \Hom(\mathbb{C}^{n},\mathbb{C}) \cong \Hom(\mathbb{C}^{n},\mathbb{C}^{n}).   $$
Similarly, the moduli space $\bE_{mni+mj} \cong \Hom(\mathbb{C}^{mn},\mathbb{C}^{mn})$.

The affine space $\bE_{ni+j}$ has a stratification $\bE_{ni+j}= \bigcup\limits_{0 \leqslant  s \leqslant n} \bE_{ni+j,s} $, where $\bE_{ni+j,s}$ consists of matrices of rank $n-s$. In particular, $\bE_{ni+j,0}$ is open and dense in $\bE_{ni+j}$. We denote $j_{\ast} {\rm{IC}}_{\bE_{ni+j,0}} \in \mathcal{D}^{b}_{ \mathbf{G}_{ni+j} \times \mathbb{T} }({\rm{MHM}}( \mathbf{E}_{ni+j}, \mathbb{Q}))^{1/2} $ by $\mF_{ij}$, where $j$ is the open embedding of $\bE_{ni+j,0}$. For $m \geqslant 1$, we can define $\bE_{mni+mj}$ and let $\bE_{nmi+mj,s}$ be the subvariety consisting of matrices of rank $mn-s$. We can define $\mF^{(m)}_{ij}=j_{\ast} {\rm{IC}}_{\bE_{mni+mj,0}}$ in a similar way.

Assume $\nu=\nu'+ni+j \in \mathbb{N}Q_{0}$, following \ref{4.3}, the induction functor 
$\mathbf{Ind}^{\nu}_{ni+j,\nu'} ( \mF_{ij} \boxtimes - ) $ defines a functor $\mD_{\nu',\omega} \rightarrow \mD_{\nu,\omega}$, which is still denoted by $\mF_{ij}$. 
We have the following commutative diagram
\[
\xymatrix{
	\bE_{ni+j} & \bE_{ni+j} \times \bE_{\nu',\omega} \ar[l]_{\pi_{1}} & \bE' \ar[l]_{p_{1}} \ar[r]^{p_{2}}	& \bE'' \ar[r]^{p_{3}} & \bE_{\nu,\omega}  \\	
	\bE_{ni+j,0} \ar[u]^{j} &\bE_{ni+j,0} \times \bE_{\nu',\omega} \ar[u]^{(j,id)} \ar[l]_{\pi_{1}} 
	&   \bE'_{i,1}  \ar[l]_{p'_{1}} \ar[r]^{p'_{2}}  \ar[u]^{j'} &  \bE''_{i,1}\ar[u]^{j''} \ar[r]^{p'_{3}}  &  \bE_{\nu,\omega} \ar[u]_{=} 
}
\]
where $\bE'_{i,1}= p^{-1}_{1}( \bE_{ni+j,0} \times \bE_{\nu',\omega} ) $ and $\bE''_{i,1}=p_{2}( \bE'_{i,1})$. Then we have the following isomorphism
\begin{equation}
	\begin{split}
		\mF_{ij}(-) & \cong (p_{3})_{\ast}(p_{2})_{\flat}p^{\ast}_{1}   \mathbf{Infl}^{\mathbf{G}_{\nu}}\mathbf{For}^{\mathbb{T}\times \mathbb{T}}_{\mathbb{T} } (\pi^{\ast}_{1} j_{\ast}\mathbb{Q}^{H}  \otimes \pi^{\ast}_{2}(-) ) \langle n^{2}+ d_{1} -d_{2} \rangle \\
		& \cong (p_{3})_{\ast}(p_{2})_{\flat}p^{\ast}_{1}   \mathbf{Infl}^{\mathbf{G}_{\nu}}\mathbf{For}^{\mathbb{T}\times \mathbb{T}}_{\mathbb{T} } ( (j,id)_{\ast}\mathbb{Q}^{H}  \otimes \pi^{\ast}_{2}(-) ) \langle n^{2}+ d_{1} -d_{2} \rangle \\
		& \cong (p_{3})_{\ast}(p_{2})_{\flat}p^{\ast}_{1}   \mathbf{Infl}^{\mathbf{G}_{\nu}}\mathbf{For}^{\mathbb{T}\times \mathbb{T}}_{\mathbb{T} }  (j,id)_{\ast}(\mathbb{Q}^{H}  \otimes (j,id)^{\ast}\pi^{\ast}_{2}(-) ) \langle n^{2}+ d_{1} -d_{2} \rangle  \\
		& \cong  (p'_{3})_{\ast}(p'_{2})_{\flat}(p'_{1})^{\ast}   \mathbf{Infl}^{\mathbf{G}_{\nu}}\mathbf{For}^{\mathbb{T}\times \mathbb{T}}_{\mathbb{T} }  (\pi'_{2})^{\ast}(-)  \langle n^{2}+ d_{1} -d_{2} \rangle,
	\end{split}
\end{equation}
where $\pi_{2}:\bE_{ni+j} \times \bE_{\nu',\omega} \rightarrow \bE_{\nu',\omega} $ and $\pi'_{2}:\bE_{ni+j,0} \times \bE_{\nu',\omega} \rightarrow \bE_{\nu',\omega} $ are projections.

Consider the following commutative diagram
\[
\xymatrix{
	\bE_{\nu',\omega } &\bE_{ni+j,0} \times \bE_{\nu',\omega} \ar[l]_{\pi'_{2}} 
	&   \bE'_{i,1}  \ar[l]_{p'_{1}} \ar[r]^{p'_{2}}  &  \bE''_{i,1} \ar[r]^{p'_{3}}  &  \bE_{\nu,\omega}   \\
	\bE_{\nu',\omega,i,0 } \ar[u]^{j_{\nu'}} &\bE_{ni+j,0} \times \bE_{\nu',\omega,i,0}  \ar[l]_{\pi'_{2}}  \ar[u]^{(id,j_{\nu'})} &\bE'_{i,0,0}  \ar[l]_{p'_{1}} \ar[r]^{p'_{2}}  \ar[u]^{j_{0}'} &  \bE''_{i,0,0}\ar[u]^{j_{0}''} \ar[r]^{p'_{3}}  & \bE_{\nu,\omega,i,0} \ar[u]_{j_{\nu}}
}
\]
where $\bE''_{i,0,0}= (p'_{3})^{-1}(\bE_{\nu,\omega,i,0}  )$ and $\bE'_{i,0,0}=(p'_{2})^{-1} (\bE''_{i,0,0}). $ Therefore we get an isomorphism of functor $(j_{\nu})^{\ast}\mF_{ij} \cong (p'_{3})_{\ast}(p'_{2})_{\flat}(p'_{1})^{\ast}   \mathbf{Infl}^{\mathbf{G}_{\nu}}\mathbf{For}^{\mathbb{T}\times \mathbb{T}}_{\mathbb{T} }  (\pi'_{2})^{\ast} (j'_{\nu})^{\ast} (-)  \langle n^{2}+ d_{1} -d_{2} \rangle. $

Notice that $\bE''_{i,0,0}$ consists of $(x,y ,\mathbf{U} )$ such that $(x,y) \in \bE_{\nu,\omega,i,0}$, $\mathbf{U}$ is $(x,y)$-invariant of dimension vector $\nu'$, and the quotient representation of $(x,y)$ on $\bV/\mathbf{U}$ belongs to $\bE_{ni+j,0}$. The variety $\bE'_{i,0,0}$ consists of $(x,y ,\mathbf{U},\rho)$ such that $(x,y ,\mathbf{U} ) \in \bE''_{i,0,0}$ and $\rho:\mathbf{U} \cong \mathbf{V}'$ is a linear isomorphism of graded spaces. Since $\nu'$ and $\nu''$ only differ at vertex $i$ and $j$, we may assume $\rho_{k}=id$ for $k \neq i,j$.  Then consider the following diagram
\[
\xymatrix{
	\bE_{\nu',\omega,i,0 } \ar[d]^{\phi_{\nu',i}} &\bE'_{i,0,0}  \ar[l]_{\pi'_{2}p'_{1}} \ar[r]^{p'_{2}}  \ar[d]^{\phi_{1}} &  \bE''_{i,0,0}\ar[d]^{\phi_{2}} \ar[r]^{p'_{3}}  & \bE_{\nu,\omega,i,0} \ar[d]_{\phi_{\nu,i}}\\
	\bE_{\dot{\nu'},\dot{\omega} } \times \mathbf{Gr}(\nu'_{i},\tilde{\nu}'_{i}) & Y_{1} \ar[l]_-{q_{1}} \ar[r]^{q_{2}} & Y_{2} \ar[r]^-{q_{3}} &  \bE_{\dot{\nu},\dot{\omega} } \times \mathbf{Gr}(\nu_{i},\tilde{\nu}_{i}), 
}
\]
where $Y_{2}$ consists of $(\dot{x},\dot{y}, V' \subseteq V  \subseteq \tilde{\mathbf{V}}, \mathbf{U}_{j} \subseteq \mathbf{V}_{j}) \in \bE_{\dot{\nu},\dot{\omega} } \times \mathbf{Fl}(\nu'_{i},\nu_{i},\tilde{\nu}_{i}) \times \mathbf{Gr}(\nu'_{j},\nu_{j}) $ such that the following conditions hold
\begin{enumerate}
	\item $(\dot{x},\dot{y}) \in  \bE_{\dot{\nu},\dot{\omega} } $, $ V' \subseteq \tilde{\mathbf{U}}$.
	\item $V',V,\mathbf{U}_{j}$  has dimension  $\nu'_{i},\nu_{i},\nu'_{j}$ respectively.
	\item $\mathbf{U}_{j} \bigoplus \limits_{k \neq i,j} \mathbf{V}_{k} \oplus \bigoplus \limits_{k \neq i} \mathbf{W}_{k} $ is $(\dot{x},\dot{y})$-invariant.
	\item $V \cap \tilde{\mathbf{U}} = V'$.
\end{enumerate}
Here for a graded space $\bV$, we denote $\bigoplus\limits_{s(e)=i} \bV_{t(e)} \oplus \mathbf{W}_{i}$ by $\tilde{\mathbf{V}}$.  The subspace $\mathbf{U}_{j} \subseteq \mathbf{V}_{j}$ induces a subspace $\tilde{\mathbf{U}}$ of $\tilde{\mathbf{V}}$.  The last condition follows from the property that the quotient of $(x,y)$ on $\mathbf{V}/\mathbf{U}$ lies in $\bE_{ni+j,0}$.

Similarly, the variety  $Y_{1}$ consists of $(\dot{x},\dot{y}, V' \subseteq V  \subseteq \tilde{\mathbf{V}}, \mathbf{U} \subseteq \mathbf{V}, \rho_{j})$ such that $(\dot{x},\dot{y}, V' \subseteq V  \subseteq \tilde{\mathbf{V}}, \mathbf{U}_{j} \subseteq \mathbf{V}_{j}) \in Y_{2}$ and $\rho_{j}: \mathbf{U}_{j} \cong \mathbf{V}'_{j} $ is a linear isomorphism.

The morphism $\phi_{2}$ sends $(x,y,\mathbf{U})$ to $(\dot{x},\dot{y}, {\rm{Im}}x(i)|_{\mathbf{U}_{i}} \subseteq {\rm{Im}}x(i), \mathbf{U}_{j} )$ and  $\phi_{1}$ sends  $(x,y ,\mathbf{U},\rho)$ to $(\dot{x},\dot{y}, {\rm{Im}}x(i)|_{\mathbf{U}_{i}} \subseteq {\rm{Im}}x(i), \mathbf{U}_{j}, \rho_{j} )$. 

The morphisms $q_{2},q_{3}$ are natural forgetting maps, and the morphism $q_{1}$ sends $(\dot{x},\dot{y}, V' \subseteq V  \subseteq \tilde{\mathbf{V}}, \mathbf{U} \subseteq \mathbf{V}, \rho_{j})$ to $(\dot{x}',\dot{y}', V')$, where $(\dot{x}',\dot{y}')$ is induced from the restriction of $\dot{x},\dot{y}$ on $\mathbf{U}_{j} \bigoplus \limits_{k \neq i,j} \mathbf{V}_{k} \oplus \bigoplus \limits_{k \neq i} \mathbf{W}_{k}$ by $\rho_{j}$. Since the right square is Cartesian, one can see that
$$(\phi_{\nu,i})_{\flat}(j_{\nu})^{\ast}\mF_{ij} \cong (q_{3})_{\ast}(q_{2})_{\flat}(q_{1})^{\ast}  (\phi_{\nu',i})_{\flat} \mathbf{Infl}^{\mathbf{G}_{\nu}}\mathbf{For}^{\mathbb{T}\times \mathbb{T}}_{\mathbb{T} }    \langle n^{2}+ d_{1} -d_{2} \rangle. $$

\subsubsection{Commutative relation}
In this and  the next  section, we only study commutative relations for $m=1$ for simplicity. However, the argument applies for arbitrary $m$.

\begin{proposition}\label{P4}
	We have an isomorphism of functors $ \mF_{ij} T_{i} \cong T_{i} \mF_{j} $.
\end{proposition}

\begin{proof}
	We take dimension vectors $\nu,\nu'$ such that $\nu=\nu'+j$. We assume $\nu''$ and $\nu'''$ are dimension vectors such that $ \nu''_{k}=\nu_{k} ,\nu'''_{k}=\nu'_{k}$ for $k \neq i$ and $\nu''_{i}+\nu_{i}=\tilde{\nu}_{i}, \nu'''_{i}+\nu'_{i}=\tilde{\nu}'_{i}$. Then we can deduce that $\nu'''+ni+j=\nu''$.
	After taking the localization with respect to  $\mathcal{N}_{\nu,\omega,i}$, the composition $T_{i} \mF_{j}$ is defined by the following diagram 
	\[
	\xymatrix{	
		\bE_{\dot{\nu'},\dot{\omega} } \times \mathbf{Gr}(\nu'_{i},\tilde{\nu}'_{i})
		&   X_{1}  \ar[l]_-{q'_{1}} \ar[r]^-{q'_{2}}   &  X_{2}  \ar[r]^-{q'_{3}}  &  \bE_{\dot{\nu},\dot{\omega} } \times \mathbf{Gr}(\nu_{i},\tilde{\nu}_{i})  \\
		& Z' \ar[u] \ar[ul]^{r_{1}} \ar[r]^{r_{2}} & Z'' \ar[u] \ar[r] \ar[rd]^{r_{3}} &  \bE_{\dot{\nu'},\dot{\omega} } \times Z_{0} \ar[u]^{pr_{1}} \ar[d]_{pr_{2}} \\
		& & &   \bE_{\dot{\nu''},\dot{\omega} } \times \mathbf{Gr}(\nu''_{i},\tilde{\nu}''_{i}),
	}
	\]
	where $X_{2}$ consists of $(\dot{x},\dot{y}, V  \subseteq \tilde{\mathbf{V}}, \mathbf{U}_{j} \subseteq \mathbf{V}_{j}) \in \bE_{\dot{\nu},\dot{\omega} } \times \mathbf{Gr}(\nu_{i},\tilde{\nu}_{i}) \times \mathbf{Gr}(\nu'_{j},\nu_{j}) $ such that the following conditions hold
	\begin{enumerate}
		\item $(\dot{x},\dot{y}) \in  \bE_{\dot{\nu},\dot{\omega} } $.
		\item $V,\mathbf{U}_{j}$  has dimension  $\nu_{i},\nu'_{j}$ respectively.
		\item $\mathbf{U}_{j} \bigoplus \limits_{k \neq i,j} \mathbf{V}_{k} \oplus \bigoplus \limits_{k \neq i} \mathbf{W}_{k} $ is $(\dot{x},\dot{y})$-invariant.
		\item $V  \subseteq \tilde{\mathbf{U}}$.
	\end{enumerate}
	The variety $ X_{1}$ consists of $(\dot{x},\dot{y}, V  \subseteq \tilde{\mathbf{V}}, \mathbf{U}_{j} \subseteq \mathbf{V}_{j}, \rho_{j})$ such that $(\dot{x},\dot{y}, V  \subseteq \tilde{\mathbf{V}}, \mathbf{U}_{j} \subseteq \mathbf{V}_{j}) \in X_{2}$ and $\rho_{j}: \mathbf{U}_{j} \cong \mathbf{V}'_{j}$ is a linear isomorphism. The morphisms $q_{1},q_{2},q_{3}$ can be defined in a similar way as \ref{4.4.1}.
	
	The variety $Z''$ is defined to be the variety such that the right square is Cartesian. More precisely, it consists of $ (\dot{x},\dot{y}, V,V''  \subseteq \tilde{\mathbf{V}}, \mathbf{U}_{j} \subseteq \mathbf{V}_{j}) \in \bE_{\dot{\nu},\dot{\omega} } \times \mathbf{Gr}(\nu_{i},\tilde{\nu}_{i}) \times \mathbf{Gr}(\nu''_{i},\tilde{\nu}_{i})  \times \mathbf{Gr}(\nu'_{j},\nu_{j})$ such that $V \cap V'' =0$ and $(\dot{x},\dot{y}, V \subseteq \tilde{\mathbf{V}}, \mathbf{U}_{j} \subseteq \mathbf{V}_{j}) \in X_{2}$. The variety $Z'$ consists of $(\dot{x},\dot{y}, V,V''  \subseteq \tilde{\mathbf{V}}, \mathbf{U}_{j} \subseteq \mathbf{V}_{j},\rho_{j})$ such that $(\dot{x},\dot{y}, V,V''  \subseteq \tilde{\mathbf{V}}, \mathbf{U}_{j} \subseteq \mathbf{V}_{j}) \in Z''$ and $\rho_{j}: \mathbf{U}_{j} \cong \mathbf{V}_{j}'$ is an isomorphism.   The morphisms $r_{2},r_{3}$ are  projections. The morphism $r_{1}$ sends $ (\dot{x},\dot{y}, V,V''  \subseteq \tilde{\mathbf{V}}, \mathbf{U}_{j} \subseteq \mathbf{V}_{j}) \in \bE_{\dot{\nu},\dot{\omega} } \times \mathbf{Gr}(\nu_{i},\tilde{\nu}_{i}) \times \mathbf{Gr}(\nu''_{i},\tilde{\nu}_{i})  \times \mathbf{Gr}(\nu'_{j},\nu_{j})$ to $(\dot{x}',\dot{y}', V')$, where $(\dot{x}',\dot{y}')$ is the representation obtained by taking restriction of $(\dot{x}, \dot{y})$ on $\mathbf{U}_{j} \bigoplus\limits_{k \neq j,i} \mathbf{V}_{k} \cong \mathbf{V}'_{j} \bigoplus\limits_{k \neq j,i} \mathbf{V}_{k}.$

	Similarly, the composition $\mF_{ij} T_{i}$ is defined by the following diagram
	\[
	\xymatrix{	
		\bE_{\dot{\nu'},\dot{\omega} } \times \mathbf{Gr}(\nu'_{i},\tilde{\nu}'_{i})
		&     &      &  \\
		\bE_{\dot{\nu'},\dot{\omega} } \times Z'_{0} \ar[u] \ar[d] &   \tilde{Z}' \ar[ul]^{\tilde{r}_{1}} \ar[l] \ar[r]^{\tilde{r}_{2}} \ar[d] & \tilde{Z}''  \ar[d] \ar[dr]^{\tilde{r}_{3}}  & \\
		\bE_{\dot{\nu'''},\dot{\omega} } \times \mathbf{Gr}(\nu'''_{i},\tilde{\nu}'''_{i})  &   Y_{1} \ar[l]_-{q_{1}} \ar[r]^{q_{2}} & Y_{2}  \ar[r]^-{q_{3}}  & \bE_{\dot{\nu''},\dot{\omega} } \times \mathbf{Gr}(\nu''_{i},\tilde{\nu}''_{i}),
	}
	\]
	where $\tilde{Z}'$  is the variety such that the left square is Cartesian. Thus it consists of $(\dot{x}'',\dot{y}'', V''' \subseteq V '' \subseteq \tilde{\mathbf{V}}'', V'  \subseteq \tilde{\mathbf{V}}'=\tilde{\mathbf{V}}''', \mathbf{U}_{j}' \subseteq \mathbf{V}_{j}'', \rho_{j})$ such that the following conditions hold 
	\begin{enumerate}
		\item $(\dot{x}'',\dot{y}'') \in  \bE_{\dot{\nu}'',\dot{\omega} } $, $ V''' \subseteq \tilde{\mathbf{U}}'$.
		\item $V''',V'',V',\mathbf{U}'_{j}$  has dimension  $\nu'''_{i},\nu''_{i},\nu'_{i},\nu'''_{j}$ respectively.
		\item $\mathbf{U}'_{j} \bigoplus \limits_{k \neq i,j} \mathbf{V}''_{k} \oplus \bigoplus \limits_{k \neq i} \mathbf{W}_{k} $ is $(\dot{x}'',\dot{y}'')$-invariant.
		\item $V'' \cap \tilde{\mathbf{U}}' =V'''$.
		\item $V''' \cap \tilde{\rho}^{-1}(V') = 0$.
	\end{enumerate}
	Here the morphism $\tilde{\rho}:  \tilde{\mathbf{U}}' \rightarrow \tilde{\mathbf{V}}'''$ is the linear isomorphism induced from $\rho_{j}$. 
	The variety $\tilde{Z}''$ consists of $(\dot{x}'',\dot{y}'', V''' \subseteq V '' \subseteq \tilde{\mathbf{V}}'',  \mathbf{U}_{j}' \subseteq \mathbf{V}_{j}'',V_{0}'  \subseteq \tilde{\mathbf{U}}')$ such that the following conditions hold 
	\begin{enumerate}
		\item $(\dot{x}'',\dot{y}'') \in  \bE_{\dot{\nu}'',\dot{\omega} } $, $ V''' \subseteq \tilde{\mathbf{U}}'$.
		\item $V''',V'',V_{0}',\mathbf{U}'_{j}$  has dimension  $\nu'''_{i},\nu''_{i},\nu'_{i},\nu'''_{j}$ respectively.
		\item $\mathbf{U}'_{j} \bigoplus \limits_{k \neq i,j} \mathbf{V}''_{k} \oplus \bigoplus \limits_{k \neq i} \mathbf{W}_{k} $ is $(\dot{x}'',\dot{y}'')$-invariant.
		\item $V'' \cap \tilde{\mathbf{U}}' =V'''$.
		\item $V''' \cap V_{0}' =0$.
	\end{enumerate}
	The morphism $\tilde{Z}' \rightarrow \tilde{Z}''$ is defined by forgetting $\rho_{j}$ and taking $V_{0}'=\tilde{\rho}^{-1}(V')$. The morphism $\tilde{r}_{3}$ is the  projection. The morphism $\tilde{r}_{1}$ sends $(\dot{x}'',\dot{y}'', V''' \subseteq V '' \subseteq \tilde{\mathbf{V}}'', V'  \subseteq \tilde{\mathbf{V}}'=\tilde{\mathbf{V}}''', \mathbf{U}_{j}' \subseteq \mathbf{V}_{j}'', \rho_{j})$ to  $(\dot{x}',\dot{y}', V')$, where $(\dot{x}',\dot{y}')$ is the representation obtained by taking restriction of $(\dot{x}, \dot{y})$ on $\mathbf{U}_{j} \bigoplus\limits_{k \neq j,i} \mathbf{V}_{k} \cong \mathbf{V}'_{j} \bigoplus\limits_{k \neq j,i} \mathbf{V}_{k}.$
	
	Notice that $\bE_{\dot{\nu},\dot{\omega} } = \bE_{\dot{\nu}'',\dot{\omega} }$ and $\nu'''_{j}= \nu'_{j}$, we can see define an  isomorphism 
	$\psi': \tilde{Z}' \rightarrow Z' $ be sending $(\dot{x}'',\dot{y}'', V''' \subseteq V '' \subseteq \tilde{\mathbf{V}}'', V'  \subseteq \tilde{\mathbf{V}}', \mathbf{U}_{j}' \subseteq \mathbf{V}_{j}'', \rho_{j})$ to $(\dot{x},\dot{y}, V, V '' \subseteq \tilde{\mathbf{V}}'', \mathbf{U}_{j}' \subseteq \mathbf{V}_{j}'', \rho_{j})$
	such that $(\dot{x},\dot{y})=(\dot{x}'',\dot{y}'')$ , $ \mathbf{U}_{j}'= \mathbf{U}_{j}$ and $V=\tilde{\rho}^{-1}(V') \subseteq \tilde{\mathbf{U}}'$.  Then from the fourth and the fifth conditions, one can check that $V \cap V''=0$. The inverse of $\psi'$ is given by taking $V'''= \tilde{\mathbf{U}} \cap V'', V'= \tilde{\rho}(V)$ and preserving the other factors.  One can define an isomorphism $\phi'': \tilde{Z''} \rightarrow Z''$ and its inverse in a similar way.  One can check by definition that these isomorphisms $\phi',\phi''$ commute with those $r_{s}, \tilde{r}_{s}, s=1,2,3$.
	
	It remains to show that the shifts on both sides coincide, then the proposition follows from base change and diagram chasing. The shifts of $\mF_{i,j}$ and $\mF_{i}$ differ by $n^{2}+\langle ni+j, \nu'''+\omega \rangle -\langle j,\nu'+\omega \rangle = n^{2}+ n\nu_{i} + 2n\nu'''_{i} $ ,here $\langle \nu,\nu'+\omega \rangle= \sum\limits_{e} \nu_{s(e)}\nu'_{ t(e)} + \sum\limits_{i} \nu_{i} \omega_{i} + \sum\limits_{i} \nu_{i}\nu'_{i} $ is the geometric form of the framed quiver.  The shifts of $T_{i}$ differ by $ \nu_{i}(\nu'''_{i}+n) -\nu^{2}_{i}+ (\nu'''_{i}+n)^{2} - (  \nu_{i}\nu'''_{i} - \nu^{2}_{i} + (\nu'''_{i})^{2} )=n^{2}+ n\nu_{i} + 2n\nu'''_{i}. $  The proof is finished.
	
\end{proof}

\begin{remark}
	If $a_{i,j}=0$, then $\mF_{ij}=\mF_{j}$. The above argument also works and shows that $\mF_{j}$ commutes with $T_{i}$. 
\end{remark}

\subsubsection{Weight filtration of $\mF^{(m)}_{ij}$}
In this section, we consider the quiver $Q=(Q_{0},Q_{1},s,t)$ such that $Q_{0}=\{i,j\}$ and there are $ \mid Q_{1} \mid = n=a_{i,j}$ arrows from $i$ to $j$.

Given $\nu \in \mathbb{N}I$, the moduli space of $Q$ is defined by $\bE_{\nu}=\bE_{\nu,0}=\bigoplus\limits_{e \in Q_{1}} \Hom(\mathbb{C}^{\nu_{s(e)}} ,\mathbb{C}^{\nu_{t(e)}} )  $. The algebraic group $\mathbf{G}_{\nu} \times \mathbb{T}$ acts on it. Take $\omega=0$ in \ref{3.3}, the induction functor defines 
$$  \mathbf{Ind}^{\nu}_{\nu'',\nu'}: \mathcal{D}^{b}_{ \mathbf{G}_{\nu''} \times \mathbb{T} }({\rm{MHM}}( \mathbf{E}_{\nu''}, \mathbb{Q}))^{1/2}   \times \mathcal{D}^{b}_{ \mathbf{G}_{\nu'} \times \mathbb{T} }({\rm{MHM}}( \mathbf{E}_{\nu'}, \mathbb{Q}))^{1/2} \rightarrow \mathcal{D}^{b}_{ \mathbf{G}_{\nu} \times \mathbb{T} }({\rm{MHM}}( \mathbf{E}_{\nu}, \mathbb{Q}))^{1/2},$$
one can see that $\mathbf{Ind}^{\nu}_{\nu'',\nu'}(A \boxtimes B)$ is pure of weight zero if $A$ and $B$ are pure of weight zero. 

For a sequence $(\mathbf{i},\mathbf{a})= (i_{1},a_{1},i_{2},a_{2} ,\cdots, i_{m},a_{m}) $ with each $i_{l} \in Q_{0}, a_{l} \in \mathbb{N}$ such that $\sum\limits_{l} a_{l}i_{l} =\nu ,$
the quiver flag variety $\tilde{\mF}_{ \mathbf{i},\mathbf{a} }$ consists of $(x, \mathbf{f})$ such that $x\in \bE_{\nu}$ and $\mathbf{f}= ( 0 =\mathbf{V}^{m} \subseteq \mathbf{V}^{m-1} \cdots \mathbf{V}^{0} =\bigoplus \limits_{i } \mathbb{C}^{\nu_{i}} )$ is a filtration of $x$-invariant subspace such that $\dim \mathbf{V}^{l-1}/\mathbf{V}^{l} =a_{l} i_{l} \in \mathbb{N}Q_{0} $.  Consider the projection $ \pi_{\mathbf{i},\mathbf{a} }:\tilde{\mF}_{ \mathbf{i},\mathbf{a} } \rightarrow \bE_{\nu}$, it is proper. Hence $L_{\mathbf{i},\mathbf{a}} =(\pi_{\mathbf{i},\mathbf{a} })_{\ast} ({\rm{IC}}_{\tilde{\mF}_{ \mathbf{i},\mathbf{a} } } ) $ is pure of weight zero, which is a semisimple complex.

Let $\mQ_{\nu}$ be the full subcategory of $\mathcal{D}^{b}_{ \mathbf{G}_{\nu} \times \mathbb{T} }({\rm{MHM}}( \mathbf{E}_{\nu}, \mathbb{Q}))^{1/2}$ generated by various $L_{\mathbf{i},\mathbf{a}} $ under $\langle - \rangle$-shifts, taking direct summand and direct sums. Let $\mK_{\nu}$ be the $\mathbb{Z}[v^{\pm}]$-module spanned by $[L], L \in \mQ_{\nu}$ such that $\langle 1 \rangle $ acts by $v$, and $[L \oplus L'] =[L] +[L']$, then 
with the induction functor $ \bigoplus_{\nu}\mK_{\nu} $ becomes an algebra, which is canonically isomorphic to the integral form of $\mathbf{U}_{v}^{-}(\mathfrak{g})$ via the map sending $\underline{\mathbb{Q}}^{H}_{\bE_{ri}}$ to $F^{(r)}_{i}$. 

Given $(\mathbf{i},\mathbf{a})= (i_{1},a_{1},i_{2},a_{2} ,\cdots, i_{m},a_{m}) $ and $(\mathbf{i}',\mathbf{a}')= (i'_{1},a'_{1},i'_{2},a'_{2} ,\cdots, i'_{l},a'_{l})$, denote   the sequence $(i_{1},a_{1},i_{2},a_{2} ,\cdots, i_{m},a_{m}, i'_{1},a'_{1},i'_{2},a'_{2} ,\cdots, i'_{l},a'_{l} )$ by $(\mathbf{i}\mathbf{i}',\mathbf{a}\mathbf{a}')$, then we have the following formula $ \mathbf{Ind}^{\nu}_{\nu'',\nu'} (L_{\mathbf{i},\mathbf{a}} \boxtimes L_{\mathbf{i}',\mathbf{a}'}  ) = L_{\mathbf{i}\mathbf{i}',\mathbf{a}\mathbf{a}'}.$  In particular, one can see that there is an isomorphism of functors
$$\mathbf{Ind}^{\nu}_{\nu'',\nu'} (L_{\mathbf{i},\mathbf{a}} \boxtimes -) \cong \mF^{(a_{1})}_{i_{1}} \mF^{(a_{2})}_{i_{2}} \cdots \mF^{(a_{m})}_{i_{m}}: \mD_{\nu',\omega} \rightarrow \mD_{\nu,\omega}.   $$

Recall that the moduli space of $\bE_{ni+j}$ has a stratification $\bE_{ni+j}= \bigcup\limits_{0 \leqslant  s \leqslant n} \bE_{ni+j,s} $, where $\bE_{ni+j,s}$ consists of matrices of rank $n-s$.  For each $0 \leqslant s \leqslant n$, the strata $\bE_{ni+j,s}$ is open and dense in $\bE_{ni+j \geqslant s}$, where $\bE_{ni+j, \geqslant s} = \bigcup\limits_{s' \geqslant s} \bE_{ni+j,s'}.$ We denote ${\rm{IC}}_{\overline{\bE}_{ni+j,s}  } \in  \mathcal{D}^{b}_{ \mathbf{G}_{ni+j} \times \mathbb{T} }({\rm{MHM}}( \mathbf{E}_{ni+j}, \mathbb{Q}))^{1/2}$ by ${\rm{IC}}_{s}$.

\begin{proposition}\label{P5}
	For each $s$, take $(\mathbf{i}_{s},\mathbf{a}_{s})=( i,n-s ,j,1  ,i,s )$. The morphism 
	$ \pi_{\mathbf{i}_{s},\mathbf{a}_{s} }:\tilde{\mF}_{ \mathbf{i}_{s},\mathbf{a}_{s} } \rightarrow \bE_{ni+j}$ has image $\bE_{ni+j ,\geqslant s}$ and $\pi_{\mathbf{i}_{s},\mathbf{a}_{s} }:\tilde{\mF}_{ \mathbf{i}_{s},\mathbf{a}_{s} } \rightarrow \bE_{ni+j,\geqslant s}$ is a small resolution. In particular, $L_{\mathbf{i}_{s},\mathbf{a}_{s}} = {\rm{IC}}_{s}.  $
\end{proposition}
\begin{proof}
	By linear algebra, we know that $\dim E_{ni+j,s} =n^{2}-s^{2}$. For each strata $\bE_{ni+j,s'}$ with $s' \geqslant s$, the fiber of $\pi_{\mathbf{i}_{s},\mathbf{a}_{s} }$ is isomorphic to $\mathbf{Gr}(s,s')$, has dimension $s's-s^{2}$. The codimension of $\bE_{ni+j,s'}$ is  $s'^{2} -s^{2}$.   If $s' > s$, $s'^{2} -s^{2}>2 (s's-s^{2} ) $, hence $\pi_{\mathbf{i}_{s},\mathbf{a}_{s} }:\tilde{\mF}_{ \mathbf{i}_{s},\mathbf{a}_{s} } \rightarrow \bE_{ni+j,\geqslant s}$ is small.
\end{proof}

\begin{corollary}\label{Co6}
	For $x_{s'} \in \bE_{ni+j , s'}$, let $i_{s'}:x_{s'} \rightarrow \bE_{ni+j ,\geqslant s}$ be the inclusion of this point.  Then $(i_{s'})^{!}  {\rm{IC}}_{s} \cong \bigoplus\limits _{\left[\begin{matrix} s' \\ s \end{matrix}\right]} \mathbb{C} \langle ss'-n^{2}  \rangle$
\end{corollary}
\begin{proof}
	Denote $\pi_{\mathbf{i}_{s},\mathbf{a}_{s} }^{-1}( x_{s}' ) $ by $X_{s'}$. By base change, we have the following isomorphism 
	$$  (i_{s'})^{!}  {\rm{IC}}_{s} \cong (\pi_{\mathbf{i}_{s},\mathbf{a}_{s} })_{\ast} {\rm{IC}}_{X_{s'}} \langle -\dim(X_{s'}) + \dim(\tilde{\mF}_{ \mathbf{i}_{s},\mathbf{a}_{s} }) \rangle  .$$
	Since $X_{s'} \cong  \mathbf{Gr}(s,s')$ and $\dim(X_{s'}) -\dim(\tilde{\mF}_{ \mathbf{i}_{s},\mathbf{a}_{s} }) =s(s'-s) - (n^{2}-s^{2}) =ss'-n^{2} ,$
	we finish the proof.
\end{proof}

The following proposition is a special case of \cite[Theorem 1.3]{perlman2021hodge}.
\begin{proposition}\label{P7} 
	The weight filtrations of $\mF_{ij} = j_{\ast} {\rm{IC}}_{\bE_{ni+j,0}} \in \mathcal{D}^{b}_{ \mathbf{G}_{ni+j} \times \mathbb{T} }({\rm{MHM}}( \mathbf{E}_{ni+j}, \mathbb{Q}))^{1/2} $ are given by $gr^{W}_{s} (\mF_{ij}) = {\rm{IC}}_{s} (-\frac{s}{2}) $ for $0 \leqslant s \leqslant n$ and $gr^{W}_{s} (\mF_{ij}) =0 $ for $s > n$.
\end{proposition}

\begin{proof}
	Take the direct sum $\bigoplus\limits_{s}  gr^{W}_{s} (\mF_{ij})$, its underlying $\mD$-module is a direct sum of IC $\mD$-modules. Since all objects we considered here is $GL(n) \times GL(n)$-equivariant, we can see that the underlying $\mD$-module of $\bigoplus\limits_{s}  gr^{W}_{s} (\mF_{ij})$ is isomorphic to $\bigoplus\limits_{s}{\rm{IC}}_{s}^{f_{s}}$ for some $f_{s} \in \mathbb{N}$.
	
	Take $i^{!}_{s'}$ on $\mF_{ij}$, we can see that 
	the underlying $\mD$-module of $ i^{!}_{0}\mF_{ij}$ is $\mathbb{C}[-n^{2} ]$ and that of $ i^{!}_{s}\mF_{ij} ,s \neq 0$ is  zero. Taking Euler characteristics and applying the above corollary, we get a family of equations
	$$ \sum\limits_{s} (-1)^{ss'} f_{s}(-1)^{s(s'-s)} \left(\begin{matrix} s' \\ s \end{matrix}\right) =0, s' \neq 0; $$
	$$ \sum\limits_{s} (-1)^{ss'} f_{s}(-1)^{s(s'-s)} \left(\begin{matrix} s' \\ s \end{matrix}\right)=1,s'=0.  $$
	The equations above imply that $f_{s}=1$ for any $s$.
	
	Now we can determine the structure of $\bigoplus\limits_{s}  gr^{W}_{s} (\mF_{ij})$. By structure theorem, it is a direct sum of $\bigoplus\limits_{s} M_{s}$ such that each $M_{s}$ has strict support on $\bE_{ni+j,\geqslant s}$. The restriction of $\bigoplus\limits_{s}  gr^{W}_{s} (\mF_{ij})$ on $\bE_{ni+j,0}$ is a constant rank
	1 variation of Hodge structure, hence $M_{0} \cong {\rm{IC}}_{0}(\frac{e_{0}}{2})$ for some $e_{0} \in \mathbb{Z}$. We can remove this direct summand and inductively show that
	$M_{s}\cong {\rm{IC}}_{s}(\frac{e_{s}}{2}) $. By a similar argument as what we have done for the underlying $\mD$-modules, we get the following equations
	$$ \sum\limits_{s} (-1)^{e_{s}} v^{ss'-n^{2}+e_{s}} \left[\begin{matrix} s' \\ s \end{matrix}\right] =0,  s' \neq 0; $$
	$$ \sum\limits_{s} (-1)^{e_{s}} v^{ss'-n^{2}+e_{s}} \left[\begin{matrix} s' \\ s \end{matrix}\right] =v^{-n^{2}},  s'= 0. $$
	It implies that $e_{s}=-s$ for each $s$, the proof is finished.
\end{proof}

As a corollary, the standard iterated cone of $\mF_{ij}$ is given by 
$$ {\rm{IC}}_{n} \langle -n \rangle \rightarrow {\rm{IC}}_{n-1} \langle -n+1 \rangle \rightarrow  \cdots \rightarrow {\rm{IC}}_{0}  \rangle. $$
Combined with Proposition \ref{P5}, we obtain an isomorphism of functors 
$$\mF_{ij} \cong  ( \mF_{j}\mF^{(n)}_{i}\langle -n \rangle \rightarrow  \mF_{i}\mF_{j}\mF^{(n-1)}_{i}\langle -n+1 \rangle \rightarrow \cdots  \rightarrow \mF^{(n)}_{i}\mF_{j}): \mD_{\nu',\omega} \rightarrow \mD_{\nu,\omega}.$$ Using the adjunction of $\mE$ and $\mF$, we can obtain the isomorphism for $\mE_{j}$.

\begin{remark}
	The  proposition above provides an isomorphism $({\rm{IC}}_{n} \langle -n \rangle \rightarrow {\rm{IC}}_{n-1} \langle -n+1 \rangle \rightarrow  \cdots \rightarrow {\rm{IC}}_{0}  \rangle) \cong j_{\ast}({\rm{IC}}_{\bE_{ni+j,0}} ) $ in $\mathcal{D}^{b}_{ \mathbf{G}_{ni+j} \times \mathbb{T} }({\rm{MHM}}( \mathbf{E}_{ni+j}, \mathbb{Q}))^{1/2}$, which is an enhancement of the results in \cite{XZ}.
\end{remark}

\begin{remark}
	We can consider $\bE_{mni+mj}$ for general $m$ and define  a functor $\mF^{(m)}_{ij}$ in a similar way. By a similar argument, we can show that $\mF^{(m)}_{ij} T_{i} \cong T_{i} \mF^{(m)}_{j}$ and the standard iterated cone of the weight filtration of $\mF^{(m)}_{ij}$ categorifies the equation $T'_{i,1} (F^{(m)}_{j})=\sum\limits_{r+s=ma_{i,j}} (-1)^{r} v_{i}^{-r} F^{(s)}_{i}F^{(m)}_{j} F^{(r)}_{i}). $
\end{remark}

\begin{remark}
	The functor $gr:  {\rm{MHM}}(X,\mathbb{Q}) \rightarrow \mathcal{O}_{T^{\ast}X}-mod$ taking associated graded modules should relate our construction with coherent sheaves on  Nakajima quiver varieties. The same commutative relations  for the second construction can be deduced from the first construction. Similarly, applying the functor $G: {\rm{MHM}}(X,\mathbb{Q}) \rightarrow \mD_{X,h}-mod$ in \cite{CDK}, we can obtain the commutative relations of $T_{i}$ and $\mE_{j},\mF_{j}$ for quantized quiver varieties considered in \cite{BR}.
\end{remark}

\section*{}
\subsection*{Acknowledgements.}
This work is partially supported by Max Planck Institute for Mathematics and  the National Natural Science Foundation of China [Grant No. 12471030]. I am very grateful to Jiepeng Fang and Jie Xiao for their detailed discussion. I am also grateful to ChatGPT for the fruitful discussions and assistance in identifying typographical errors and improving the grammar of this paper.

\end{spacing}

\bibliography{mybibfile}

\end{document}